\documentclass[a4paper,11pt]{article}
\usepackage[T1]{fontenc}
\usepackage{lmodern,amsmath,amssymb,amsthm,booktabs}
\usepackage[english]{babel}
\usepackage[margin=26mm]{geometry}
\usepackage{microtype,needspace}
\usepackage[hidelinks,pdfusetitle,bookmarksnumbered]{hyperref}
\newtheorem{theorem}{Theorem}
\newtheorem{lemma}{Lemma}
\newtheorem{proposition}{Proposition}
\theoremstyle{definition}
\newtheorem{assumption}{Assumption}
\theoremstyle{plain}
\numberwithin{equation}{section}
\newcommand{\E}{\mathbb E}
\newcommand{\N}[1]{\lVert#1\rVert_2}
\newcommand{\F}{\mathcal F}
\newcommand{\ind}{\mathcal E}
\newcommand{\Hn}[1]{\lVert#1\rVert_{\mathcal H}}
\newcommand{\eps}{\varepsilon}
\newcommand{\Var}{\mathcal V}
\newcommand{\osc}{\operatorname{osc}}
\newcommand{\RR}{\mathsf R}
\newcommand{\R}{\mathbb R}
\newcommand{\tr}{^{\mathsf T}}
\newcommand{\pot}{\mathcal A_\varphi}
\newcommand{\ddt}{\mathrm d}
\newcommand{\best}{e_N^{\mathrm{best}}}
\newcommand{\dd}{\,\mathrm d}
\title{Convergence and sharp rates for adaptive time discretization
of fully coupled forward--backward SDEs}
\author{Xichuan \textsc{Zhang}\thanks{
      ORCID: \href{https://orcid.org/0000-0001-6671-1743}{0000-0001-6671-1743}.}}
\date{}

\begin{document}
\maketitle
\begin{abstract}
We study adaptive time discretization of fully coupled forward--backward stochastic differential equations under a contraction condition.
On any deterministic grid, an error indicator combining within-step coefficient residuals and orthogonal backward increments bounds the squared strong error of the conditional Euler solution up to a constant independent of the grid.
Under time continuity of the coefficients outside a common null set, only persistent intervals contribute to the limiting global indicator on nested bisection grids.
Bulk or maximum marking with a fixed positive fraction on infinitely many rounds ensures convergence of both the global indicator and the strong error, without requiring the maximum step size to vanish.
Without time regularity, we establish a uniform bound on the sum of mean-square orthogonal backward increments weighted by inverse step lengths.
For $\eta$-Hölder time dependence and exact solves and indicators, bulk marking with a length cutoff yields a strong error bound of order $B^{-\min(1/2,\eta)}$ on the grid with the smallest indicator among those visited with at most $B$ intervals.
For each $\eta$, one fixed equation gives a matching lower bound on every deterministic grid with $N$ intervals.
For two nonlinear families, the adaptive method attains the optimal deterministic-grid Euler rates of $N^{-1}$ and $N^{-1/2}$, respectively, at every iterate when the prefix marking fraction is fixed below one.
In the family with random control, an oscillatory diffusion profile $t^\alpha\chi(1/t)$, with fixed positive amplitude, $0<\alpha<1/2$, and nonconstant analytic periodic $\chi$, leads to an improvement in strong convergence order from $1/4+\alpha/2$ on uniform grids to $1/2$ on adaptive grids.
We also establish sufficient conditions for convergence with inexact solves and indicators.
\end{abstract}

\noindent\textbf{Keywords.}
FBSDEs, a posteriori error estimation, adaptive time discretization, strong convergence, convergence rates.

\section{Introduction}\label{sec:introduction}

In a fully coupled forward--backward stochastic differential equation (FBSDE), the forward state $X$ starts at a prescribed value and the backward state $Y$ satisfies a terminal condition.
The control $Z$ is the Brownian integrand in the backward equation.
Inserting a time node can change $Y$ at earlier times and $X$ at later times, so a new solve can change indicators even on unrefined intervals.
We ask when indicator-driven refinement ensures strong convergence, how many intervals certify a prescribed accuracy, and when local refinement improves the strong convergence order over uniform grids.

We use a single deterministic time grid for all Brownian paths.
Our squared strong error combines the maximum nodal mean-square error in $(X,Y)$ with the integrated mean-square error in $Z$.
Two examples with zero drift and driver isolate distinct sources of error even for exact discrete solutions.
With diffusion $\sigma(t)=t$ and terminal function $g(x)=x$, the error comes from within-step variation of $\sigma$.
With $\sigma=1$ and $g(x)=\sin x$, both states are exact at the nodes.
Here the error comes from the \emph{orthogonal backward increment}, the part of each backward increment left after subtracting its conditional mean and its linear projection onto the Brownian increment (Section~\ref{sec:residual-comparison}).

Antonelli~\cite{antonelli} proves solvability under restrictions on the Lipschitz constants.
Peng and Wu~\cite{pw} treat arbitrary time horizons under monotonicity conditions, while Ma, Wu, Zhang and Zhang~\cite{mwzz} study well-posedness via regular decoupling fields.
Delarue and Menozzi~\cite{dm} construct a space-time discretization using quasilinear parabolic equations.
For forward coefficients independent of $Z$, Bender and Zhang~\cite[Eq.~(1.1)]{bz} analyze time discretization and Markovian iteration.
Yang, Zhao and Zhou~\cite{yzz} relate consistency, stability and mean-square convergence in a probabilistic discretization framework.
We consider fully coupled FBSDEs under the explicit stability condition in Assumption~\ref{ass:stability}.

For a posteriori error estimation, Bender and Steiner~\cite{bs} establish two-sided $L^2$ estimates for backward stochastic differential equations (BSDEs).
Reisinger, Stockinger and Zhang~\cite{rsz} compare approximations of fully coupled McKean--Vlasov FBSDEs with discrete and continuous solutions, with coefficient and path regularity terms entering the continuous error estimate.
Feng and Garry~\cite{fg} obtain analogous two-sided estimates for systems with jumps.
For deep BSDE methods, Han and Long~\cite{hl} establish error bounds for coupled systems, while Negyesi, Huang and Oosterlee~\cite{nho} allow the drift to depend on $Z$.
Under smoothness assumptions, Bender and Flierl~\cite[Eq.~(1) and Thm.~3.1]{bf} allow coupling through
$Z$ in the drift, with diffusion $\sigma(t,X_t,Y_t)$.
X.~Zhang~\cite{xz} accounts for a mismatch between an auxiliary forward input and the approximation of the backward state.
Our focus is on how the time discretization error behaves under successive local refinements.

J.~Zhang~\cite{jz} studies $L^2$ regularity for BSDEs with path-dependent terminal data.
Gobet and Labart~\cite{gl} analyze the contribution of the forward Euler error.
Gobet and Makhlouf~\cite{gm} and Geiss, Geiss and Gobet~\cite{ggg} relate temporal regularity to irregular terminal data.
Sepp\"al\"a~\cite{sep} studies optimal deterministic time grids for stochastic integral approximation.
For forward stochastic differential equations, Hoel, H\"app\"ol\"a and Tempone~\cite{hht} use a mean-square error expansion to guide pathwise refinement, while Merle and Prohl~\cite{mp} select time steps using weak error estimates.
Majee and Prohl~\cite{majee} analyze residual-based adaptivity for a stochastic heat equation.

In adaptive approximation, Binev, Fierro and Veeser~\cite{bfv} obtain near-best trees under subadditivity of local errors.
Adaptive finite element analysis distinguishes persistent elements~\cite{msv} and studies stability on unchanged elements and reduction on refined ones~\cite{cfpp}.
For ordinary differential equations, Feischl and Niederkofler~\cite{fn} and Feischl, Nick and Niederkofler~\cite{fnn} compare adaptive time stepping with the best attainable rates.
For fully coupled FBSDEs, does a rate hold on every current grid or only on a grid selected from those visited so far?

Section~\ref{sec:time-error-bound} combines residuals along the frozen-coefficient extension of the Euler solution with the mean square $Q_i$ of the orthogonal backward increment to form a local indicator $S_i$.
Theorem~\ref{th:reliability} bounds the squared strong error by a grid-independent multiple of $\ind(\pi)=\sum_i S_i$.

On nested bisection grids, an interval is \emph{persistent} if it is never bisected after it appears.
Under time continuity of the coefficients outside a common null set, only persistent intervals contribute to the limiting indicator (Section~\ref{sec:convergence}, Theorem~\ref{th:adaptive}).
Bulk marking~\cite{dorfler} captures a fixed fraction of the total indicator, while maximum marking selects an interval attaining at least a fixed fraction of the largest local indicator.
Either rule on infinitely many rounds ensures strong convergence without requiring the maximum step size to vanish.

Writing $h_i$ for the step length, we bound $\sum_i Q_i/h_i$ uniformly over all deterministic grids without assuming time regularity (Section~\ref{sec:quantitative-bisection}).
X.~Zhang~\cite[Eq.~(3.9)]{xz} uses the same weights in a discrete residual.
Under $\eta$-H\"older time dependence, intervals of length at most $d$ contribute at most $C d^{\min(1,2\eta)}$ to the global indicator.
Bulk marking with a length cutoff then yields the sharp worst-case strong error rate $B^{-\min(1/2,\eta)}$ on the grid with the smallest indicator among those visited with at most $B$ intervals (Theorem~\ref{th:interval-count}).

Uniform grids attain the same worst-case order.
Section~\ref{sec:fixed} shows when refinement improves the order for fixed equations.
Sorting intervals by decreasing indicator, we take the shortest prefix carrying at least a fixed fraction $0<\theta'<1$ of the total.
We bisect the prefix in full or apply the length cutoff before bisection.
Comparison with a nonincreasing quantity gives optimal deterministic-grid Euler rates on every current grid.
The order is one for a family with deterministic control and $Q_i=0$ (Proposition~\ref{prop:gain}) and one half for a family with random control and $Q_i$ comparable to $h_i^2$ (Theorem~\ref{th:rotation}).
For the latter, an oscillatory diffusion profile $t^\alpha\chi(1/t)$ with nonconstant analytic periodic $\chi$ reduces the uniform-grid order to $1/4+\alpha/2$ for fixed positive amplitude and $0<\alpha<1/2$.

Section~\ref{sec:inexact} gives separate conditions for convergence of the exact Euler solutions under inexact marking and of the supplied approximations on selected rounds.
Section~\ref{sec:discussion} concludes.

\section{The conditional Euler scheme and error indicators}\label{sec:time-error-bound}

\subsection{Problem setting and Euler discretization}
Let $T>0$ and let $(\Omega,\mathcal F,\mathbb P)$ be a probability space carrying a $d$-dimensional Brownian motion $W=(W_t)_{0\leq t\leq T}$ with its augmented natural filtration $(\mathcal F_t)_{0\leq t\leq T}$.
For a deterministic initial value $x_0\in\mathbb R^n$, consider the fully coupled FBSDE
\begin{equation}\label{eq:fbsde}
 \begin{aligned}
 dX_t &= b(t,X_t,Y_t,Z_t)\,dt
       +\sigma(t,X_t,Y_t,Z_t)\,dW_t,
 &X_0&=x_0,\\
 dY_t &=-f(t,X_t,Y_t,Z_t)\,dt+Z_t\,dW_t,
 &Y_T&=g(X_T).
 \end{aligned}
\end{equation}
Here $X_t\in\mathbb R^n$, $Y_t\in\mathbb R^m$ and $Z_t\in\mathbb R^{m\times d}$.
The coefficients $b$, $\sigma$ and $f$ take values in $\mathbb R^n$, $\mathbb R^{n\times d}$ and $\mathbb R^m$, respectively, and $g:\mathbb R^n\to\mathbb R^m$.
We use $|\cdot|$ for the Euclidean norm of vectors and the Hilbert--Schmidt norm of matrices, and $\|\cdot\|_{\rm op}$ for the induced operator norm.
For a square-integrable random variable $U$, we write $\N{U}=(\E|U|^2)^{1/2}$.
Let $\mathcal H$ denote the space of predictable processes with finite norm $\Hn{U}=(\int_0^T\E|U_t|^2\,dt)^{1/2}$, identified up to $dt\,d\mathbb P$-almost everywhere equality.
A square-integrable solution of~\eqref{eq:fbsde} consists of continuous adapted states with $\E\sup_{t\le T}(|X_t|^2+|Y_t|^2)<\infty$ and a control $Z\in\mathcal H$.
State uniqueness is up to indistinguishability, and control uniqueness is in $\mathcal H$.

\begin{assumption}[Coefficient bounds]\label{ass:coefficients}
The coefficients $b,\sigma,f$ are deterministic, jointly measurable and defined at every time $t\in[0,T]$.
For each $k\in\{b,\sigma,f\}$, $\sup_{t\in[0,T]}|k(t,0,0,0)|<\infty$.
There are nonnegative constants $L_{kx},L_{ky},L_{kz}$ such that, for every $t$ and all arguments,
\[
 |k(t,x,y,z)-k(t,x',y',z')|
 \le L_{kx}|x-x'|+L_{ky}|y-y'|+L_{kz}|z-z'|.
\]
The terminal function $g$ is deterministic and $L_g$-Lipschitz.
\end{assumption}

The constants in Assumption~\ref{ass:coefficients} determine the nonnegative matrix
\begin{equation}\label{eq:stability-matrix}
 \mathsf K=(\kappa_{ij})_{i,j=1}^2=
 \begin{pmatrix}
 T L_{bx}+\sqrt T L_{\sigma x}
 &T L_{by}+\sqrt T(L_{\sigma y}+L_{bz})+L_{\sigma z}\\
 L_g+T L_{fx}&T L_{fy}+\sqrt T L_{fz}
 \end{pmatrix}.
\end{equation}
The rows control the forward state and the backward pair $(Y,Z)$, respectively, in the fixed-point maps below.

\begin{assumption}[Stability]\label{ass:stability}
The entries of $\mathsf K$ satisfy
\[
 \kappa_{11}<1,\qquad \kappa_{22}<1,\qquad
 \lambda:=\det(I-\mathsf K)
 =(1-\kappa_{11})(1-\kappa_{22})-\kappa_{12}\kappa_{21}>0.
\]
\end{assumption}

For the nonnegative matrix $\mathsf K$, Assumption~\ref{ass:stability} is equivalent to $\rho(\mathsf K)<1$: its smaller eigenvalue is at most $\min(\kappa_{11},\kappa_{22})$, and its larger eigenvalue is at least $\max(\kappa_{11},\kappa_{22})$.
With fixed Lipschitz constants, $\kappa_{11},\kappa_{22}\to0$ and $\lambda\to1-L_gL_{\sigma z}$ as $T\to0$.
Thus $L_gL_{\sigma z}<1$ suffices for sufficiently small $T$.

Let $\pi=\{0=t_0<\cdots<t_N=T\}$ be a deterministic time grid.
For $i=0,\ldots,N-1$, define
\[
 I_i=[t_i,t_{i+1}),\qquad h_i=t_{i+1}-t_i,
 \qquad h_\pi=\max_{0\leq i<N}h_i.
\]
Write $\Delta W_i=W_{t_{i+1}}-W_{t_i}$ and $\E_i[\cdot]=\E[\cdot\mid\F_{t_i}]$.

We count intervals rather than nodes, so $\#\pi=N$.
Integer subscripts in $(X_i,Y_i,Z_i)$ denote discrete values, whereas $X_{t_i}$ and $Y_{t_i}$ denote the continuous states at the nodes.
For $k\in\{b,\sigma,f\}$, set $k_i=k(t_i,X_i,Y_i,Z_i)$.
The conditional Euler scheme is given by
\begin{equation}\label{eq:scheme}
 \begin{aligned}
 X_{i+1}&=X_i+h_i b_i+\sigma_i\Delta W_i,
 &X_0&=x_0,\\
 Y_i&=\E_i[Y_{i+1}]+h_i f_i,
 &Y_N&=g(X_N),\\
 Z_i&=\frac{1}{h_i}\E_i[Y_{i+1}\Delta W_i^\top].
 &&
 \end{aligned}
\end{equation}
Until Section~\ref{sec:inexact}, we assume exact Euler solves, conditional expectations and indicator evaluations.
With the same Brownian motion driving both systems, we define the squared strong error by
\begin{equation}\label{eq:error}
 e_\pi^2=
 \max_{0\leq i\leq N}
 \E[|X_{t_i}-X_i|^2+|Y_{t_i}-Y_i|^2]
 +\sum_{i=0}^{N-1}\int_{I_i}\E|Z_t-Z_i|^2\,dt.
\end{equation}

\subsection{Local error indicators and reliability}
To measure within-step coefficient variation, define the frozen-coefficient extension on $I_i$ by
\[
 \begin{aligned}
 \bar X_t&=X_i+(t-t_i)b_i
             +\sigma_i(W_t-W_{t_i}),\\
 \bar Y_t&=Y_i-(t-t_i)f_i
             +Z_i(W_t-W_{t_i}),\\
 Z_t^\pi&=Z_i.
 \end{aligned}
\]
Set $\bar X_T=X_N$ and $\bar Y_T=Y_N$.
For integration, the formulas on $(t_i,t_{i+1}]$ give predictable representatives differing only at the nodes.

For $t\in I_i$ and $k\in\{b,\sigma,f\}$, the coefficient residual
\[
 R_t^k=k(t,\bar X_t,\bar Y_t,Z_i)-k_i
\]
measures the change in the coefficient along the frozen extension.
The forward extension is continuous, whereas the backward extension may jump at the next node.
By~\eqref{eq:scheme}, this jump is
\[
 \xi_i=Y_{i+1}-\bar Y_{t_{i+1}-}
      =Y_{i+1}-\E_i[Y_{i+1}]-Z_i\Delta W_i.
\]
By~\eqref{eq:scheme} and $\E_i[\Delta W_i\Delta W_i^\top]=h_i I_d$,
\[
 \E_i[\xi_i]=0,\qquad \E_i[\xi_i\Delta W_i^\top]=0.
\]
We call $\xi_i$ the \emph{orthogonal backward increment}: the part of $Y_{i+1}$ remaining after subtracting its conditional mean and its linear projection onto $\Delta W_i$ with $\F_{t_i}$-measurable coefficients.

To treat the drift and driver residuals together, we write $R_t=(R_t^b,R_t^f)$ and define
\[
 A_i=\int_{I_i}R_t\,dt,\qquad
 \mu_i=\E_i[A_i].
\]
Define the local indicator $S_i$ by
\begin{align}
 B_i&=\tfrac{T}{h_i}\E|\mu_i|^2,&
 V_i&=\E|A_i-\mu_i|^2,&
 G_i&=h_i\int_{I_i}\E|R_t|^2\,dt,\nonumber\\
 D_i^\sigma&=\int_{I_i}\E|R_t^\sigma|^2\,dt,&
 Q_i&=\E|\xi_i|^2,&
 S_i&=B_i+V_i+G_i+D_i^\sigma+Q_i.
 \label{eq:budget}
\end{align}
Here $B_i$ and $V_i$ measure the conditional mean and centered parts of $A_i$, while $G_i$ controls partial-step integrals.
By It\^o isometry, $D_i^\sigma$ is the mean square of the stochastic integral of $R^\sigma$ over $I_i$.
All five terms depend only on the data and the current Euler solution.

Conditional orthogonality and Cauchy--Schwarz give $\N{\mu_i}^2+V_i=\N{A_i}^2\le G_i$.
In particular,
\begin{equation}\label{eq:interval-bounds}
 B_i\le T\int_{I_i}\E|R_t|^2\,dt,\qquad V_i\le G_i .
\end{equation}
Define the global error indicator and its reduced version by
\[
 \ind(\pi)=\sum_i S_i,\qquad
 \ind_4(\pi)=\sum_i(S_i-V_i)=\sum_i(B_i+G_i+D_i^\sigma+Q_i).
\]
We use $\ind(\pi)$ for marking.
Although the reduced indicator $\ind_4(\pi)$ already suffices for reliability, retaining $V_i$ in $S_i$ gives the centered residual separate weight in grid selection.

\begin{theorem}[Reliability of the error indicator]
\label{th:reliability}
Under Assumptions~\ref{ass:coefficients} and~\ref{ass:stability}, the continuous FBSDE~\eqref{eq:fbsde} and the conditional Euler scheme~\eqref{eq:scheme} on every deterministic time grid admit unique square-integrable adapted solutions.

Let $\mathbf 1=(1,1)^\top$ and
\[
 v=(v_1,v_2)^\top=(I-\mathsf K)^{-1}\mathbf 1.
\]
Then the squared strong error satisfies
\begin{equation}\label{eq:upper}
 e_\pi^2
 \le C_{\rm rel}\,\ind_4(\pi)
 \le C_{\rm rel}\,\ind(\pi),
 \qquad
 C_{\rm rel}=4(v_1^2+2v_2^2).
\end{equation}
The constant $C_{\rm rel}$ is independent of the grid; no restriction on the step lengths or their ratios is required.
\end{theorem}
\begin{proof}
\emph{Step 1. Fixed-point maps in continuous and discrete time.}
We construct fixed-point maps by evaluating the coefficients and terminal function at an input triple and computing an output triple, denoted by primes.

For the continuous map $\mathcal T$, take adapted mean-square continuous states $X^{\rm in},Y^{\rm in}$ and $Z^{\rm in}\in\mathcal H$.
Freeze the driver at this input by setting $f_t^{\rm in}=f(t,X_t^{\rm in},Y_t^{\rm in},Z_t^{\rm in})$, and define $b_t^{\rm in}$ and $\sigma_t^{\rm in}$ in the same way.
Define the forward output and the terminal variable for the backward equation by
\[
 X'_t=x_0+\int_0^t b_s^{\rm in}\,ds+\int_0^t\sigma_s^{\rm in}\,dW_s,
 \qquad
 \Gamma=g(X_T^{\rm in})+\int_0^T f_s^{\rm in}\,ds .
\]
For the backward pair, let $M_t=\E[\Gamma\mid\F_t]$.
Take $Z'$ to be the unique integrand in its Brownian martingale representation and subtract the accumulated driver to obtain $Y'$,
\[
 M_t=M_0+\int_0^t Z'_s\,dW_s,\qquad
 Y'_t=M_t-\int_0^t f_s^{\rm in}\,ds .
\]
Since $Y'_T=g(X_T^{\rm in})$ and $dY'_t=-f_t^{\rm in}\,dt+Z'_t\,dW_t$, the fixed points of $\mathcal T$ are exactly the solutions of~\eqref{eq:fbsde} (the converse follows from the martingale representation of the backward equation).

For the grid map $\mathcal T_\pi$, take square-integrable adapted inputs $X_j^{\rm in},Y_j^{\rm in}$ for $0\le j\le N$ and $Z_i^{\rm in}$ for $0\le i<N$.
For $k\in\{b,\sigma,f\}$, set
\[
 k_i^{\rm in}=k(t_i,X_i^{\rm in},Y_i^{\rm in},Z_i^{\rm in}),\qquad
 \Gamma_\pi=g(X_N^{\rm in})+\sum_{i=0}^{N-1}h_i f_i^{\rm in}.
\]
Define the output states at each node and then the output control on each interval by
\[
 \begin{aligned}
 X'_j&=x_0+\sum_{i<j}(h_i b_i^{\rm in}+\sigma_i^{\rm in}\Delta W_i),\\
 Y'_j&=\E_j[\Gamma_\pi]-\sum_{i<j}h_i f_i^{\rm in}
      =\E_j\!\left[g(X_N^{\rm in})+\sum_{i\ge j}h_i f_i^{\rm in}\right],\\
 Z'_i&=h_i^{-1}\E_i[Y'_{i+1}\Delta W_i^\top].
 \end{aligned}
\]
The past driver terms are $\F_{t_j}$-measurable, so the two expressions for $Y'_j$ agree.
By the tower property, $Y'_i=\E_i[Y'_{i+1}]+h_i f_i^{\rm in}$ and $Y'_N=g(X_N^{\rm in})$.
Conversely, iterating this recursion gives the displayed formula.
Thus the fixed points of $\mathcal T_\pi$ are exactly the solutions of~\eqref{eq:scheme}.

\emph{Step 2. A contraction estimate common to all grids.}
For two input triples, write $\delta X=X^{\rm in}-\widetilde X^{\rm in}$ and define $\delta Y,\delta Z$ analogously.
Denote the corresponding output differences by $\delta X',\delta Y',\delta Z'$.
Measure the input differences by
\[
 U=\sup_t\N{\delta X_t},\qquad
 H=\max\{\sup_t\N{\delta Y_t},\Hn{\delta Z}\}.
\]
On a grid take the maxima over the nodes and identify controls with step processes, so $\Hn{\delta Z}^2=\sum_i h_i\E|\delta Z_i|^2$.
Use $U',H'$ for the corresponding output differences.

For the grid map extend coefficient differences by their left-endpoint values on each step.
For both maps the Lipschitz bounds, the triangle inequality and $\int_0^T\N{\delta Z_s}\,ds\le\sqrt T H$ give
\begin{align*}
 \int_0^T\N{\delta k_s}\,ds
 &\le T(L_{kx}U+L_{ky}H)+\sqrt T L_{kz}H,\qquad k=b,f,\\
 \Hn{\delta\sigma}
 &\le\sqrt T(L_{\sigma x}U+L_{\sigma y}H)+L_{\sigma z}H .
\end{align*}
By It\^o isometry, $U'\le\int_0^T\N{\delta b_s}\,ds+\Hn{\delta\sigma}\le\kappa_{11}U+\kappa_{12}H$.
For the backward state, the conditional expectation representation gives
\[
 \sup_t\N{\delta Y'_t}\le L_gU+\int_0^T\N{\delta f_s}\,ds
 \le\kappa_{21}U+\kappa_{22}H .
\]
The same right-hand side bounds $\N{\delta\Gamma}$ and, on a grid, $\N{\delta\Gamma_\pi}$.
In continuous time It\^o isometry gives $\Hn{\delta Z'}=\N{\delta\Gamma-\E_0[\delta\Gamma]}\le\N{\delta\Gamma}$.

The discrete control requires a projection.
For $\Psi\in L^2(\F_T;\mathbb R^m)$ define
\begin{equation}\label{eq:control-projection}
 z_i(\Psi)=h_i^{-1}\E_i[\Psi\Delta W_i^\top],\qquad
 \Delta M_i=\E_{i+1}[\Psi]-\E_i[\Psi].
\end{equation}
Conditional Cauchy--Schwarz gives $h_i|z_i(\Psi)|^2\le d\,\E_i|\Psi|^2$.
The tower property and the conditional covariance of $\Delta W_i$ yield
\[
 \E_i[\Delta M_i\Delta W_i^\top]
 =\E_i[\Psi\Delta W_i^\top]=h_i z_i(\Psi)
 =\E_i[(z_i(\Psi)\Delta W_i)\Delta W_i^\top].
\]
Thus $z_i(\Psi)\Delta W_i$ is the orthogonal projection of $\Delta M_i$ onto the products $A\Delta W_i$ with $A\in L^2(\F_{t_i};\mathbb R^{m\times d})$.
Orthogonality across steps then gives
\begin{equation}\label{eq:projection-bound}
 \sum_i h_i\N{z_i(\Psi)}^2
 \le\sum_i\N{\Delta M_i}^2
 =\N{\Psi-\E_0[\Psi]}^2\le\N{\Psi}^2 .
\end{equation}
In $Y'_{i+1}$ the sum of driver terms through $i$ is $\F_{t_i}$-measurable, so $Z'_i=z_i(\Gamma_\pi)$.
Applying~\eqref{eq:projection-bound} to the difference of the two terminal variables $\Gamma_\pi$ gives the same bound as for the backward state.
Combining the bounds gives, componentwise,
\begin{equation}\label{eq:map-estimate}
 \binom{U'}{H'}\le\mathsf K\binom{U}{H}.
\end{equation}

By Assumption~\ref{ass:stability},
\[
 (I-\mathsf K)^{-1}=\lambda^{-1}
 \begin{pmatrix}1-\kappa_{22}&\kappa_{12}\\
                 \kappa_{21}&1-\kappa_{11}\end{pmatrix}
 \ge0,\qquad v=\mathbf 1+\mathsf K v\ge\mathbf 1 .
\]
For the distance $D=\max\{U/v_1,H/v_2\}$, denoted by $D_\pi$ on the grid, \eqref{eq:map-estimate} bounds the output vector by $D\mathsf K v=D(v-\mathbf 1)$.
Dividing each row by its weight gives
\[
 \max\{U'/v_1,H'/v_2\}\le qD,\qquad
 q=\max_{j=1,2}(1-1/v_j)<1 .
\]
The weights and $q$ are independent of the grid.

Both input spaces are complete in the respective distances.
In continuous time, uniform $L^2$ limits preserve adaptedness and mean-square continuity.
Left-endpoint step approximations converge in $\mathcal H$ by uniform mean-square continuity, providing predictable representatives for integration.
Nodal values, including the terminal value, are specified by the mean-square continuous family.
The controls belong to the complete space $\mathcal H$.
The discrete input space is a finite product of $L^2$ spaces.
Assumption~\ref{ass:coefficients} ensures square integrability of the frozen coefficients and terminal data.
The integral representations and~\eqref{eq:projection-bound} show that both maps preserve their input spaces.
Moreover, the continuous outputs have continuous state versions with square-integrable path suprema by the martingale maximal inequality and Cauchy--Schwarz.
Banach's fixed-point theorem therefore gives existence and uniqueness of both solutions.

\emph{Step 3. Accumulation of residuals.}
For deterministic $t\in[0,T]$, define the forward and backward remainders
\[
 D^x(t)=\int_0^t R_s^b\,ds+\int_0^t R_s^\sigma\,dW_s,\qquad
 D^y(t)=\int_t^T R_s^f\,ds+\sum_{i:\,t_{i+1}>t}\xi_i.
\]
On either $[0,t]$ or $[t,T]$, let $\mathcal I$ index the whole intervals and let $J\subset I_j$ be the possible partial interval.
The integral of $R=(R^b,R^f)$ over this range splits into
\[
 \sum_{i\in\mathcal I}\mu_i
 +\sum_{i\in\mathcal I}(A_i-\mu_i)+\int_J R_s\,ds .
\]
The last term is absent at a grid point.
Weighted Cauchy--Schwarz gives
\[
 \N{\sum_{i\in\mathcal I}\mu_i}^2
 \le\left(\sum_{i\in\mathcal I}\frac{h_i}{T}\right)
     \sum_{i\in\mathcal I}B_i\le\sum_{i\in\mathcal I}B_i .
\]
The centered terms are martingale differences since $A_i$ is $\F_{t_{i+1}}$-measurable and $\E_i[A_i-\mu_i]=0$.
Their sum has squared norm $\sum_{i\in\mathcal I}V_i$, bounded by $\sum_{i\in\mathcal I}G_i$ by~\eqref{eq:interval-bounds}.
For a partial interval, Cauchy--Schwarz gives $\N{\int_J R_s\,ds}^2\le |J|\int_J\E|R_s|^2\,ds\le G_j$.
Since $j\notin\mathcal I$, the bounds for whole and partial intervals use disjoint contributions of $G_i$.
Consequently,
\begin{equation}\label{eq:accumulation}
 \N{\sum_{i\in\mathcal I}\mu_i}^2
 +\N{\sum_{i\in\mathcal I}(A_i-\mu_i)}^2
 +\N{\int_J R_s\,ds}^2
 \le\sum_i(B_i+G_i).
\end{equation}

Taking the drift or driver component preserves~\eqref{eq:accumulation}.
For the remaining terms, It\^o isometry and orthogonality of distinct jumps give
\[
 \N{\int_0^t R_s^\sigma\,dW_s}^2\le\sum_i D_i^\sigma,\qquad
 \N{\sum_{i:\,t_{i+1}>t}\xi_i}^2
 =\sum_{i:\,t_{i+1}>t}Q_i .
\]
When $t$ lies inside a step, the jump sum includes the next node.
The identity uses orthogonality across grid steps, not conditional centering at $t$.
Each remainder consists of at most four terms whose squared norms sum to at most $\ind_4(\pi)$.
Hence
\[
 \max\{\N{D^x(t)},\N{D^y(t)}\}\le2\sqrt{\ind_4(\pi)} .
\]

\emph{Step 4. Comparison with the continuous solution.}
Let $U,H$ be the norms from Step 2 applied to the differences between $(X,Y,Z)$ and $(\bar X,\bar Y,Z^\pi)$.
They are finite by the extension formulas.
For $k\in\{b,\sigma,f\}$ and $s\in I_i$, set $k_s^\pi=k_i$ and write
\[
 \delta k_s=k(s,X_s,Y_s,Z_s)-k(s,\bar X_s,\bar Y_s,Z_s^\pi).
\]
The difference from $k_s^\pi$ is $\delta k_s+R_s^k$.
Summing the forward steps and subtracting from the continuous equation gives
\[
 X_t-\bar X_t=\int_0^t\delta b_s\,ds
               +\int_0^t\delta\sigma_s\,dW_s+D^x(t).
\]
For the backward state we sum from $t$ to $T$, including exactly the jumps after $t$.
This gives
\[
 \bar Y_t=g(X_N)+\int_t^T f_s^\pi\,ds
       -\int_t^T Z_s^\pi\,dW_s-\sum_{i:\,t_{i+1}>t}\xi_i .
\]
Subtracting this identity from the backward equation yields
\[
 Y_t-\bar Y_t+\int_t^T(Z_s-Z_s^\pi)\,dW_s=F(t),\qquad
 F(t):=g(X_T)-g(X_N)+\int_t^T\delta f_s\,ds+D^y(t).
\]
The coefficient estimates in Step 2 use only the input norms, so they apply even though $\bar Y$ can jump.
Since $\bar X_T=X_N$, Step 3 now gives
\[
 U\le\kappa_{11}U+\kappa_{12}H+2\sqrt{\ind_4(\pi)},\qquad
 \N{F(t)}\le\kappa_{21}U+\kappa_{22}H+2\sqrt{\ind_4(\pi)} .
\]
Conditioning at $t$ gives $Y_t-\bar Y_t=\E[F(t)\mid\F_t]$.
At $t=0$ the stochastic integral therefore equals $F(0)-\E_0[F(0)]$.
By It\^o isometry,
\[
 \Hn{Z-Z^\pi}=\N{F(0)-\E_0[F(0)]}\le\N{F(0)} .
\]
Thus $H\le\sup_t\N{F(t)}$.
Combining the two rows and applying the nonnegative inverse from Step 2 yields
\[
 (I-\mathsf K)\binom{U}{H}\le2\sqrt{\ind_4(\pi)}\,\mathbf 1,
 \qquad
 \binom{U}{H}\le2\sqrt{\ind_4(\pi)}\,v .
\]
Since the extensions agree with the Euler states at the nodes, \eqref{eq:error} yields
\[
 e_\pi^2\le U^2+2H^2\le4(v_1^2+2v_2^2)\ind_4(\pi)
 \le C_{\rm rel}\ind(\pi).\qedhere
\]
\end{proof}

\subsection{Residual comparisons and lack of a converse bound}
\label{sec:residual-comparison}

\paragraph{Cumulative equation discrepancies.}
Evaluate the residual formulas of~\cite{rsz} on the exact solution of~\eqref{eq:scheme}, omitting law dependence and using steps $h_i$.
Equation numbers for~\cite{rsz} refer to the arXiv version.
The initial, terminal and forward discrepancies vanish, while the backward recursion gives
\[
 Y_k-Y_0+\sum_{i<k}(h_i f_i-Z_i\Delta W_i)
 =\sum_{i<k}\xi_i=:M_k.
\]
The process $(M_k)$ is a discrete martingale orthogonal to the sampled Brownian motion, and $\E|M_k|^2=\sum_{i<k}Q_i$.
The estimator in~\cite[Eq.~(1.2)]{rsz} takes the maximum over nodes, whereas~\cite[Eq.~(3.1)]{rsz} subtracts $M_k$ when this martingale is supplied.
Thus
\[
 \ind_\pi^{\rm RSZ}(X,Y,Z)=\max_k\E|M_k|^2=\sum_i Q_i,\qquad
 \ind_\pi^{\rm RSZ}(X,Y,Z,M)=0.
\]
The continuous error estimate in~\cite[Sec.~4]{rsz} also accounts for coefficient and path regularity under their hypotheses.
Our bound \eqref{eq:upper} supplements $\sum_i Q_i$ with coefficient residuals along the frozen extensions.

For example, take $x_0=0$, $b=f=0$, $\sigma(t)=t$ and $g(x)=x$.
Then $Y=X$, $Z_t=t$, $Y_i=X_i$ and $Z_i=t_i$, so $\xi_i=0$ on every interval.
By It\^o isometry,
\[
 \E|X_{t_j}-X_j|^2=\sum_{i<j}\int_{I_i}(t-t_i)^2\,dt
 =\tfrac13\sum_{i<j}h_i^3.
\]
The backward nodal error has the same value, and the integrated control error is $\sum_i h_i^3/3$.
Consequently,
\[
 e_\pi^2=3\sum_i D_i^\sigma=\sum_i h_i^3>0.
\]
The diffusion residual thus detects a time discretization error that is not captured by the orthogonal increments alone.

\paragraph{Weighted one-step residuals.}
For the exact Euler solution with $\hat U_i=Y_i$, the terminal and control mismatches vanish.
In~\cite[Eqs.~(3.7)--(3.9) and Cor.~3.5]{xz}, $R_i^X=0$ and $R_i^Y=\xi_i$, giving $\sum_i Q_i/h_i$.
The bounds in~\cite[Thm.~3.2]{xz} also include the maximum step.
On uniform grids this sum equals $\E|M_N|^2/h$.
Under the hypotheses of~\cite[Prop.~4.1]{rsz}, it is bounded as $h\to0$ if both the squared time modulus and the path regularity term are $O(h)$.
Lemma~\ref{lem:weighted-jumps} bounds the sum on arbitrary deterministic grids under Assumptions~\ref{ass:coefficients} and~\ref{ass:stability}, without time regularity.

To illustrate the effect of weighting, take $x_0=0$, $b=f=0$, $\sigma=1$ and $g(x)=\sin x$.
By It\^o's formula and independence of Brownian increments,
\[
 X_t=W_t,\qquad Y_t=e^{(t-T)/2}\sin W_t,\qquad
 Z_t=e^{(t-T)/2}\cos W_t=\E[\cos W_T\mid\F_t].
\]
The Euler states are exact at the nodes.
Since $Z$ is a martingale, conditional It\^o isometry gives
\[
 h_i Z_i=\E_i[(Y_{t_{i+1}}-Y_{t_i})\Delta W_i]
 =\E_i\int_{I_i}Z_t\,dt=h_i Z_{t_i}.
\]
Thus $\xi_i=\int_{I_i}(Z_t-Z_{t_i})\,dW_t$.
All coefficient residuals vanish, and $e_\pi^2=\sum_i Q_i$.
Using the martingale property and $\E|Z_t|^2=e^{-T}\cosh t$, we obtain on a uniform grid of step $h$
\[
 \sum_i Q_i=e^{-T}\left(\sinh T-h\sum_{i=0}^{N-1}\cosh t_i\right)
 =\tfrac12 e^{-T}(\cosh T-1)h+O(h^2),
\]
where the last equality follows from the trapezoidal rule.
Thus the weighted sum $\sum_i Q_i/h$ tends to a strictly positive constant even though $e_\pi^2=\sum_i Q_i\to0$.

\paragraph{Failure of a converse error bound.}
On the single interval $[0,1]$, take $x_0=0$, $\sigma=1$, $b(t)=\sin(2\pi t)$ and $f=g=0$.
The exact and Euler drift increments both vanish, so the nodal states and control are exact.
However,
\[
 e_\pi^2=0,\qquad
 \ind_4(\pi)=\ind(\pi)=G_0=\int_0^1\sin^2(2\pi t)\,dt=\tfrac12.
\]
Hence no grid-independent $C_{\rm eff}>0$ can satisfy $C_{\rm eff}\ind_4(\pi)\le e_\pi^2$ on all deterministic grids under Assumptions~\ref{ass:coefficients} and~\ref{ass:stability} alone.

\section{Convergence under local refinement}\label{sec:convergence}

\subsection{Consistency of left-endpoint sampling}

To isolate the effect of left-endpoint sampling, let $\Theta_t=(X_t,Y_t,Z_t)$ and define
\[
 \tau_\pi^2=\sum_{k\in\{b,\sigma,f\}}\sum_i\int_{I_i}
      \E|k(t_i,\Theta_t)-k(t,\Theta_t)|^2\,dt .
\]
This quantity uses the exact solution and enters only the analysis.

\begin{assumption}[Time continuity]\label{ass:time}
There is a Lebesgue null set $A\subset[0,T]$ such that, for every $t\notin A$, the map $s\mapsto k(s,x,y,z)$ is continuous at $t$ for all $(x,y,z)$ and every $k\in\{b,\sigma,f\}$.
\end{assumption}

\begin{proposition}[Consistency of left-endpoint sampling]
\label{prop:consistency}
Let Assumptions~\ref{ass:coefficients} and~\ref{ass:stability} hold.
Along any sequence of deterministic grids with $h_\pi\to0$ and $\tau_\pi\to0$, we have
\[
 \ind(\pi)\to0,\qquad e_\pi\to0.
\]
Under Assumption~\ref{ass:time}, $h_\pi\to0$ implies $\tau_\pi\to0$.
\end{proposition}

Unlike the states, the control $Z$ is defined only up to $dt\,d\mathbb P$-null sets.
Rather than sampling $Z$ at the nodes, we use the adapted step projection, defined for $U\in\mathcal H$ by
\begin{equation}\label{eq:step-projection}
 (P_\pi U)_t=h_i^{-1}\E_i\int_{I_i}U_s\,ds,\qquad t\in I_i .
\end{equation}
This is the orthogonal projection in $\mathcal H$ onto the processes that are constant on each $I_i$ with $\F_{t_i}$-measurable values.
For coupled McKean--Vlasov FBSDEs, Reisinger, Stockinger and Zhang~\cite{rszpath} establish quantitative path regularity estimates under hypotheses including a Lipschitz decoupling field.
Here we require only $\Hn{Z-P_\pi Z}\to0$ as $h_\pi\to0$, which follows by density from $Z\in\mathcal H$.
Appendix~\ref{app:sampling-proof} compares the exact nodal states and projected control with the Euler fixed point.

\paragraph{Failure without consistent time sampling.}
Changing a coefficient on a Lebesgue null set of times can change its left-endpoint samples without changing the continuous solution~\cite[Sec.~1.1]{kw}.
Let $T=1$, let $D$ be the dyadic rationals in $[0,1]$, and take $g(x)=x$, $x_0=0$ and $\phi(x,y,z)=(\sin(y-x)+\sin(z-1))/16$.
Set $b=\mathbf 1_D+\phi$, $\sigma=1+\phi$ and $f=-b$.
Each coordinate Lipschitz constant of $\phi$ is at most $1/16$.
With these bounds, the rows of $\mathsf K$ are $(1/8,1/4)$ and $(17/16,1/8)$, so Assumption~\ref{ass:stability} holds with $\lambda=1/2$.
The time dependence through $\mathbf 1_D$ violates Assumption~\ref{ass:time}, although $\mathbf 1_D=0$ Lebesgue-a.e.

The continuous solution is $X=Y=W$ and $Z=1$, since $\phi$ vanishes along these processes and $\mathbf 1_D$ integrates to zero.
On any deterministic grid, substitution into~\eqref{eq:scheme} gives
\[
 Z_i=1,\qquad X_i=Y_i=W_{t_i}+\sum_{j<i}h_j\mathbf 1_D(t_j).
\]
The frozen-coefficient extensions satisfy $\bar X_t=\bar Y_t$ and $\phi(\bar X_t,\bar Y_t,Z_i)=0$.
Hence, almost everywhere on $I_i$,
\[
 R_t^b=-R_t^f=-\mathbf 1_D(t_i),\qquad R_t^\sigma=0,\qquad \xi_i=0.
\]
Writing $m_\pi=\sum_i h_i\mathbf 1_D(t_i)$, we obtain from the error and indicator definitions
\[
 e_\pi^2=2m_\pi^2,\qquad
 \ind(\pi)=2m_\pi+2\sum_i h_i^2\mathbf 1_D(t_i).
\]
On uniform grids with $N=2^j$, every left endpoint is dyadic, so $e_\pi^2=2$ even as $h_\pi\to0$.
For $N=3^j$, only the origin is a dyadic left endpoint, so $m_\pi=1/N$ and $e_\pi^2=2/N^2$.
On dyadic grids, quadrature at dyadic times alone would miss the drift and driver residuals entirely, since they vanish there.
This example also shows why numerical evaluation of the indicator requires quadrature error control.

\subsection{Persistent intervals and convergence under marking}\label{sec:adaptive}

Proposition~\ref{prop:consistency} requires $h_\pi\to0$, but local refinement can leave coarse intervals intact indefinitely.

Starting from a finite deterministic grid $\pi_0$, obtain $\pi_{n+1}$ from $\pi_n$ by finitely many midpoint bisections.
Identify each grid with its intervals and write $S_n(I)$ for the local indicator~\eqref{eq:budget} of the exact Euler solution on $\pi_n$.
Let $\mathcal P$ consist of the \emph{persistent} intervals, those belonging to every $\pi_n$ from some round onwards.
Even their indicators can change after a new solve.

\begin{assumption}[Marking with exact indicators]\label{ass:mark}
Fix $0<\theta\le1$.
On infinitely many rounds $n$, a nonempty set $\mathcal M_n\subseteq\pi_n$ is marked and all its intervals are bisected.
On each of these rounds, at least one of the following inequalities holds:
\[
 \begin{aligned}
 \text{Bulk marking}\qquad
 &\sum_{I\in\mathcal M_n}S_n(I)\geq\theta\ind(\pi_n),\\
 \text{Maximum marking}\qquad
 &\max_{I\in\mathcal M_n}S_n(I)\geq\theta\max_{I\in\pi_n}S_n(I).
 \end{aligned}
\]
\end{assumption}

The two rules may alternate on the selected rounds.
Additional bisections are allowed, and intervening rounds need not satisfy either rule.

\begin{theorem}[Persistent intervals and convergence under marking]
\label{th:adaptive}
Let Assumptions~\ref{ass:coefficients}--\ref{ass:time} hold.
Consider any infinite sequence of nested grids generated by midpoint bisections as above.

\emph{(i) Local decay.}
For any collection $\mathcal A_n\subseteq\pi_n$ satisfying
\[
 d_n=\max_{I\in\mathcal A_n}|I|\longrightarrow0,
\]
with $d_n=0$ if $\mathcal A_n$ is empty, we have
\begin{equation}\label{eq:local-decay}
 \sum_{I\in\mathcal A_n}S_n(I)\longrightarrow0.
\end{equation}

\emph{(ii) Persistent-interval identity.}
The limit $S_\infty(I)=\lim_{n\to\infty}S_n(I)$ exists for every $I\in\mathcal P$, and
\begin{equation}\label{eq:persistent-limit}
 \lim_{n\to\infty}\ind(\pi_n)
 =\sum_{I\in\mathcal P}S_\infty(I)<\infty.
\end{equation}

\emph{(iii) Convergence under marking.}
If Assumption~\ref{ass:mark} also holds, then
\[
 \ind(\pi_n)\longrightarrow0,\qquad e_{\pi_n}\longrightarrow0,
\]
without requiring $h_{\pi_n}\to0$.
If refinement stops at a zero global indicator, the strong error on that grid is zero.
\end{theorem}

Gantner and Praetorius~\cite{gp} use stability on unchanged elements and reduction on refined elements to establish estimator convergence.
Here we derive local decay from convergence of the discrete processes on nested grids, without assuming stability or reduction of individual indicators.
Marking enters only when we eliminate the persistent contributions.

\begin{proof}
\emph{Step 1. Convergence of the discrete processes on nested grids.}
For $t\in I=[a,c)\in\pi_n$, let $a_n(t)=a$ be the left endpoint of $I$.
Let $\Theta^n=(X^n,Y^n,Z^n)$ be the piecewise constant extension of the exact Euler solution, taking the left-endpoint values on each interval.
For $k\in\{b,\sigma,f\}$, write
\[
 k_n(t)=k(a_n(t),\Theta_t^n).
\]
For triples, the $\mathcal H$ norm denotes the sum of the three component norms.
We prove convergence in this product space and convergence of the terminal states in $L^2$, without identifying the limits with the continuous solution.

For each $t<T$, the interval containing $t$ either eventually persists or shrinks to zero under repeated bisection.
Thus $a_n(t)$ converges to a limit $a_\infty(t)$, which equals $t$ in the latter case.
For a fixed triple $V$ in the product space, $k(a_n(t),V_t)\to k(a_\infty(t),V_t)$ almost everywhere.
On shrinking intervals this follows from Assumption~\ref{ass:time}; on persistent intervals the sampled time is eventually constant.
The uniform linear growth in Assumption~\ref{ass:coefficients} allows us to apply dominated convergence in $\mathcal H$.
Moreover,
\[
 \Hn{k(a_n(\cdot),V_n)-k(a_\infty(\cdot),V)}
 \le C\Hn{V_n-V}+\Hn{k(a_n(\cdot),V)-k(a_\infty(\cdot),V)}
\]
so the convergence also holds for varying inputs $V_n\to V$ in $\mathcal H$.
Throughout the proof, $C$ is independent of the grids and may change between estimates.

On each grid, iterate the fixed-point map $\mathcal T_{\pi_n}$ from the zero triple.
We prove convergence across grids by induction on the iteration number.
The initial triples agree.
Suppose the input triples converge in $\mathcal H$ and their terminal states in $L^2$.
For this iteration, denote the sampled input coefficients by $b_n,\sigma_n,f_n$ and the terminal forward input by $\chi_n$.
Define
\[
 \Gamma_n=g(\chi_n)+\int_0^T f_n(s)\,ds,
\]
and let $\eta_n$ be the martingale representation integrand satisfying
\[
 \E[\Gamma_n\mid\F_t]
 =\E\Gamma_n+\int_0^t\eta_n(s)\,dW_s.
\]
By It\^o isometry and the contraction of conditional centering in $L^2$,
\[
 \Hn{\eta_n-\eta_m}\le\N{\Gamma_n-\Gamma_m}
 \le L_g\N{\chi_n-\chi_m}+\sqrt T\Hn{f_n-f_m}.
\]
Thus $\Gamma_n$ and $\eta_n$ converge in their respective spaces.

Let $P_n=P_{\pi_n}$ be the adapted step projection~\eqref{eq:step-projection}.
For $a=a_n(t)$, the outputs of the discrete fixed-point map satisfy
\begin{align*}
 X_t^{\rm out,n}
 &=x_0+\int_0^a b_n(s)\,ds
       +\int_0^a\sigma_n(s)\,dW_s,\\
 Y_t^{\rm out,n}
 &=\E[\Gamma_n\mid\F_a]
       -\int_0^a f_n(s)\,ds,\\
 Z^{\rm out,n}&=P_n\eta_n.
\end{align*}
Indeed, on $I_i$ the output control is $h_i^{-1}\E_i[\Gamma_n\Delta W_i^\top]=h_i^{-1}\E_i\int_{I_i}\eta_n(s)\,ds$ by conditional It\^o isometry.

Define $U_n(s)$ as the state pair given by the first two expressions with $a$ replaced by $s\in[0,T]$.
Cauchy--Schwarz, It\^o isometry and conditional expectation give
\begin{align*}
 \sup_s\N{U_n(s)-U_m(s)}
 &\le\sqrt T\big(\Hn{b_n-b_m}+\Hn{f_n-f_m}\big)\\
 &\quad+\Hn{\sigma_n-\sigma_m}+\N{\Gamma_n-\Gamma_m}.
\end{align*}
The right-hand side vanishes as $n,m\to\infty$.
Each $U_n$ is mean-square continuous by its integral representation, so the uniform $L^2$ limit $U$ is also mean-square continuous.
Consequently
\[
 \N{U_n(a_n(t))-U(a_\infty(t))}
 \le\sup_s\N{U_n(s)-U(s)}+\N{U(a_n(t))-U(a_\infty(t))}\to0 .
\]
Dominated convergence gives convergence of the step states in $\mathcal H$, while the uniform $L^2$ convergence at $s=T$ gives convergence of their terminal values.

On a child interval every constant measurable at the parent left endpoint is still admissible, by the filtration property.
Thus the ranges of the orthogonal projections $P_n$ are nested.
For any fixed process $\psi\in\mathcal H$ and $m\geq n$, orthogonality gives
\[
 \|P_m\psi-P_n\psi\|_{\mathcal H}^2
 =\|P_m\psi\|_{\mathcal H}^2
  -\|P_n\psi\|_{\mathcal H}^2.
\]
Since $\|P_n\psi\|_{\mathcal H}$ is nondecreasing and bounded by $\|\psi\|_{\mathcal H}$, the sequence $P_n\psi$ converges in $\mathcal H$.
Writing $\eta$ for the limit of $\eta_n$ at this iteration, we have $\Hn{P_n\eta_n-P_n\eta}\le\Hn{\eta_n-\eta}\to0$.
This proves convergence of the output controls in $\mathcal H$ and completes the induction.
The limit of $P_n\eta$ need not equal $\eta$ on persistent intervals.

Write $V_n^{(j)}$ for the $j$th iterate and $V_n^{\rm E}$ for the exact Euler fixed point, including terminal states.
Assumption~\ref{ass:coefficients} bounds $D_{\pi_n}(V_n^{(1)},0)$ uniformly, since at zero input only $x_0$, $g(0)$ and the coefficients at the origin enter the output.
Summing successive distances using the common factor $q<1$ gives
\[
 D_{\pi_n}(V_n^{(j)},V_n^{\rm E})
 \le \sum_{\ell=j}^{\infty}q^\ell D_{\pi_n}(V_n^{(1)},0)
 \le C q^j/(1-q).
\]
To compare grids, let $\|\cdot\|_*$ be the sum of the product $\mathcal H$ norm and the two terminal $L^2$ norms.
On each grid, this norm of a difference is bounded by a grid-independent multiple of its distance $D_{\pi_n}$, using $\Hn{X^n}\le\sqrt T\max_i\N{X_i}$ and the analogous bound for $Y^n$.
Consequently,
\[
 \|V_n^{\rm E}-V_m^{\rm E}\|_*
 \le 2C q^j/(1-q)+\|V_n^{(j)}-V_m^{(j)}\|_* .
\]
Letting $n,m\to\infty$ at fixed $j$ and then $j\to\infty$ shows that the fixed points are Cauchy in the common norm.
By completeness, they converge, and so do their sampled coefficients by the initial coefficient estimate.

For the remainder of the proof, use $b_n,\sigma_n,f_n$, $\Gamma_n$ and $\eta_n$ for the quantities associated with these exact Euler fixed points.
The same representation gives $\eta_n\to\eta$ in $\mathcal H$ and $Z^n=P_n\eta_n$.

\medskip
\emph{Step 2. Decay of local error indicators on short intervals.}
We still impose no marking condition.
Let $\mathcal A_n$ and $d_n$ be as in (i), and let $\mathcal U_n$ denote the union of these intervals.
We prove~\eqref{eq:local-decay}.

Let $\bar X^n,\bar Y^n$ be the frozen extensions on $\pi_n$.
On $I_i\in\mathcal A_n$ the forward increment is $(t-t_i)b_i+\sigma_i(W_t-W_{t_i})$.
Its two terms are orthogonal because the coefficients are $\F_{t_i}$-measurable.
Integrating gives
\[
 \int_{I_i}\E|\bar X_t^n-X_t^n|^2\,dt
 =\tfrac{h_i^3}{3}\E|b_i|^2+\tfrac{h_i^2}{2}\E|\sigma_i|^2.
\]
The backward formula replaces $(b_i,\sigma_i)$ by $(-f_i,Z_i)$.
Summing and using $h_i\le d_n$ yields
\begin{align*}
 &\|\mathbf 1_{\mathcal U_n}(\bar X^n-X^n)\|_{\mathcal H}^2
 +\|\mathbf 1_{\mathcal U_n}(\bar Y^n-Y^n)\|_{\mathcal H}^2\\
 &\quad\leq
 C d_n^2\big(
 \|b_n\|_{\mathcal H}^2+\|f_n\|_{\mathcal H}^2
 \big)\\
 &\qquad
 +C d_n\big(
 \|\sigma_n\|_{\mathcal H}^2+\|Z^n\|_{\mathcal H}^2
 \big).
\end{align*}
The right-hand side tends to zero since $d_n\to0$ and Step 1 provides uniform $\mathcal H$ bounds for all four processes.

Let $\Theta^\infty$ denote the strong limit of $\Theta^n$ in $\mathcal H$.
By Assumption~\ref{ass:time},
\[
 \mathbf 1_{\mathcal U_n}(t)
 \big[
 k(t,\Theta_t^\infty)
 -k(a_n(t),\Theta_t^\infty)
 \big]
 \longrightarrow0
 \quad\text{in }\mathcal H.
\]
Indeed, on $\mathcal U_n$ the two time arguments differ by at most $d_n$, while the uniform linear growth of the coefficients provides a square-integrable majorant.

Write $\bar\Theta^n=(\bar X^n,\bar Y^n,Z^n)$ and define $R_t^{k,n}=k(t,\bar\Theta_t^n)-k(a_n(t),\Theta_t^n)$.
Inserting the two evaluations at $\Theta^\infty$ gives
\begin{align*}
 \Hn{\mathbf 1_{\mathcal U_n}R^{k,n}}
 &\le C\Hn{\mathbf 1_{\mathcal U_n}(\bar\Theta^n-\Theta^n)}
      +2C\Hn{\Theta^n-\Theta^\infty}\\
 &\quad+\Hn{\mathbf 1_{\mathcal U_n}\big(k(\cdot,\Theta^\infty)
                -k(a_n(\cdot),\Theta^\infty)\big)}.
\end{align*}
All terms on the right tend to zero.
Summing~\eqref{eq:interval-bounds} over $\mathcal A_n$ and using $h_i\le d_n$ gives
\[
 \sum_{I_i\in\mathcal A_n}(B_i+V_i+G_i+D_i^\sigma)
 \le (T+2d_n)\sum_{k\in\{b,f\}}\Hn{\mathbf 1_{\mathcal U_n}R^{k,n}}^2
       +\Hn{\mathbf 1_{\mathcal U_n}R^{\sigma,n}}^2\to0.
\]

It remains to estimate the contribution of the orthogonal backward increments.
On the current grid, the martingale representation satisfies
\[
 \E_i[\Gamma_n]
 =Y_i+\sum_{j<i}h_jf_j.
\]
Taking increments and inserting the discrete backward equation gives
\[
 \int_{I_i}\eta_n\,dW
 =Y_{i+1}-Y_i+h_i f_i=Z_i\Delta W_i+\xi_i.
\]
Subtracting the Brownian projection gives $\xi_i=\int_{I_i}(\eta_n-Z^n)\,dW$.
Hence, by It\^o isometry,
\[
 \sum_{I_i\in\mathcal A_n}Q_i
 =\|\mathbf 1_{\mathcal U_n}(I-P_n)\eta_n\|_{\mathcal H}^2.
\]

To estimate this local projection error without assuming $h_{\pi_n}\to0$, take a simple predictable process $\psi$ with $l$ deterministic breakpoints.
Let $\mathcal V_n$ be the union of the intervals in $\mathcal A_n$ containing a breakpoint in their interior.
Then $|\mathcal V_n|\le l d_n$, and $P_n\psi=\psi$ on $\mathcal U_n\setminus \mathcal V_n$ almost everywhere.
Multiplication by the characteristic function of a union of grid intervals commutes with $P_n$.
Since $I-P_n$ is an orthogonal projection, we obtain
\[
 \Hn{\mathbf 1_{\mathcal U_n}(I-P_n)\eta_n}
 \le\Hn{\eta_n-\eta}+\Hn{\eta-\psi}+\Hn{\mathbf 1_{\mathcal V_n}\psi}.
\]
The first term tends to zero by Step 1, and the last tends to zero by absolute continuity of the integral.
Taking the limsup as $n\to\infty$ and then approximating $\eta$ by such processes $\psi$ shows that the sum of the $Q_i$ over $\mathcal A_n$ tends to zero.

Combining the estimates for all five contributions establishes~\eqref{eq:local-decay}.
It also holds along any subsequence of rounds, by taking $\mathcal A_n=\varnothing$ on all omitted rounds.

\medskip
\emph{Step 3. Limit on persistent intervals.}
Fix a persistent interval $I=[a,c)\in\mathcal P$.
On $I$, the discrete processes and sampled coefficients are constant in time for all sufficiently large $n$.
Their values therefore converge in $L^2(\mathbb P)$ by Step 1, since $|I|>0$.

The definitions of the frozen-coefficient extensions and It\^o isometry give convergence of the extensions in $\mathcal H$ on $I$.
By Assumption~\ref{ass:coefficients} the residuals converge there.
For example, writing $A^{(n)}(I)=\int_I(R_t^{b,n},R_t^{f,n})\,dt$ and $\mu_n(I)=\E[A^{(n)}(I)\mid\F_a]$, we have
\[
 \N{\mu_n(I)-\mu_m(I)}\le\N{A^{(n)}(I)-A^{(m)}(I)}
 \le |I|^{1/2}\sum_{k\in\{b,f\}}\Hn{\mathbf 1_I(R^{k,n}-R^{k,m})}.
\]
The same bound for $A^{(n)}(I)-A^{(m)}(I)$ gives convergence of the integrated residuals and their centered parts in $L^2$.
Since the interval length is fixed, $B,V,G$ and $D^\sigma$ all converge on $I$.

The orthogonal backward increment contribution also converges because
\[
 Q_n(I)=
 \|\mathbf 1_I(\eta_n-Z^n)\|_{\mathcal H}^2
\]
and both $\eta_n$ and $Z^n$ converge strongly in $\mathcal H$.
Thus every persistent interval has a limiting local error indicator $S_\infty(I)$.

For $j\geq1$, define
\[
 F_j=\{I\in\mathcal P:|I|\geq T2^{-j}\}.
\]
Only finitely many intervals in the bisection trees of the initial grid have length at least $T2^{-j}$.
Each such interval either persists, is eventually bisected, or never appears.
Hence, for fixed $j$ and sufficiently large $n$, the intervals of $\pi_n$ of length at least $T2^{-j}$ are exactly those in $F_j$.

It follows from~\eqref{eq:local-decay} that
\[
 \lim_{j\to\infty}\limsup_{n\to\infty}
 \sum_{I\in\pi_n\setminus F_j}S_n(I)=0.
\]
Indeed, if this failed, for some $\epsilon>0$ and arbitrarily large $j$ we could choose increasing $n_j$ after the stabilization at level $j$ with complementary sum above $\epsilon$.
Every cell of $\pi_{n_j}\setminus F_j$ would then have length below $T2^{-j}$, contradicting~\eqref{eq:local-decay} along this subsequence.

For each fixed $j$, the sum over $F_j$ satisfies
\[
 \lim_{n\to\infty}\sum_{I\in F_j}S_n(I)
 =\sum_{I\in F_j}S_\infty(I).
\]
Set $L_j=\sum_{I\in F_j}S_\infty(I)$ and let $\epsilon_j$ be the limsup of the complementary sum over $\pi_n\setminus F_j$.
Nonnegativity and the finite-sum limit yield
\[
 L_j\le\liminf_n\ind(\pi_n)\le\limsup_n\ind(\pi_n)\le L_j+\epsilon_j.
\]
Since $\epsilon_j\to0$, the limsup is finite and the difference between the limsup and liminf is zero.
As $F_j$ increases to $\mathcal P$, nonnegativity gives $L_j\uparrow\sum_{I\in\mathcal P}S_\infty(I)$, proving~\eqref{eq:persistent-limit}.

\medskip
\emph{Step 4. From marking to global convergence.}
Consider the rounds selected in Assumption~\ref{ass:mark}.
Every marked interval is bisected and never reappears.
There are only finitely many intervals in the initial bisection trees above any fixed positive length.
Thus the maximum length of the marked intervals tends to zero along the selected rounds.
By~\eqref{eq:local-decay},
\[
 \sum_{J\in\mathcal M_n}S_n(J)\longrightarrow0
\]
along the selected rounds.

Fix any persistent interval $I\in\mathcal P$.
For all sufficiently large selected rounds, $I\in\pi_n$.
Under bulk marking, $\theta S_n(I)\le\theta\ind(\pi_n)$ is bounded by the marked sum.
Under maximum marking, we have
\[
 \theta S_n(I)\le\theta\max_{J\in\pi_n}S_n(J)
 \le\max_{J\in\mathcal M_n}S_n(J)\le\sum_{J\in\mathcal M_n}S_n(J).
\]
Under either rule, $\theta S_n(I)$ is bounded by the marked sum, which tends to zero.
Since $\theta>0$ is fixed and $S_n(I)$ has a limit, we obtain $S_\infty(I)=0$.

Since this holds for every persistent interval,~\eqref{eq:persistent-limit} gives $\ind(\pi_n)\to0$ along the entire sequence, not only on the selected rounds.
The reliability bound~\eqref{eq:upper} yields $e_{\pi_n}\to0$ and also proves that $\ind(\pi)=0$ implies $e_\pi=0$.
\end{proof}

Under Assumptions~\ref{ass:coefficients}--\ref{ass:mark}, Theorem~\ref{th:adaptive} ensures that any positive global indicator tolerance is reached in finitely many rounds.
The following example shows that the maximum step size need not vanish.
Take $T=1$, $x_0=0$, $b=f=0$, $g(x)=x$ and $\sigma(t)=(t-1/2)_+$.
Then $Y=X$ and $Z_t=\sigma(t)$.
Starting with two equal intervals, the local indicator is zero on the left half and equals $h_i^3/3$ on each interval in the right half.
Bisecting one maximizer, or using the shortest prefix in decreasing indicator order carrying at least half the global indicator, refines only the right half.
Thus $h_{\pi_n}=1/2$ throughout, while $e_{\pi_n}\to0$.
Appendix~\ref{app:marking-limits} shows that convergence can fail when the marking fraction tends to zero and that the global indicator can remain unchanged for several rounds.

\section{Interval count and sharp convergence rates}
\label{sec:quantitative-bisection}

Theorem~\ref{th:adaptive} allows arbitrarily many extra bisections.
To bound the interval count, we specify a refinement rule and estimate the indicator on short intervals, starting with the orthogonal increments.

\begin{lemma}[Weighted orthogonal increments]\label{lem:weighted-jumps}
Under Assumptions~\ref{ass:coefficients} and~\ref{ass:stability}, there is a grid-independent constant $C_Q$ such that the exact solution of~\eqref{eq:scheme} on every deterministic grid satisfies
\begin{equation}\label{eq:weighted-jumps}
 \sum_i Q_i/h_i\le C_Q .
\end{equation}
\end{lemma}

Appendix~\ref{app:weighted-jumps} proves a uniform Lipschitz bound $M$ for the backward state maps $u_i$, with $L_{\sigma z}M<1$.
For smooth data, a matrix estimate bounds the conditional expected sum of future gradient variances.
Gaussian projection and smoothing yield~\eqref{eq:weighted-jumps}.

\begin{assumption}[H\"older continuity in time]\label{ass:time-modulus}
For some $0<\eta\le1$ and $H<\infty$, each $k\in\{b,\sigma,f\}$ satisfies
\[
 |k(t,w)-k(u,w)|\le H(1+|w|)|t-u|^\eta
 \quad\text{for all }t,u\in[0,T],\quad w=(x,y,z).
\]
\end{assumption}

\paragraph{Bulk marking with a length cutoff.}
Fix $0<\theta<\theta'\le1$.
On each grid with $\ind(\pi)>0$, order the intervals by decreasing local indicator, breaking ties from left to right.
Take the shortest prefix whose indicator sum is at least $\theta'\ind(\pi)$.
Within this prefix, retain all intervals of length at least $\ell$, where $\ell$ is the largest length for which the retained sum is at least $\theta\ind(\pi)$.
Such a cutoff exists because the full prefix satisfies this inequality.
Bisect each retained interval once, make no other splits, and solve again.
Stop when $\ind(\pi)=0$.
The gap $\theta'-\theta$ allows short intervals to be discarded while preserving the bulk marking condition.

\begin{theorem}[Interval count for a prescribed accuracy]
\label{th:interval-count}
Let Assumptions~\ref{ass:coefficients}, \ref{ass:stability} and~\ref{ass:time-modulus} hold and set $\nu=\min(1,2\eta)$.
On every deterministic grid,
\begin{equation}\label{eq:weighted-local-sum}
 \sum_i S_i/h_i^\nu\le C_*,
 \qquad \sum_{h_i\le d}S_i\le C_*d^\nu \quad(d>0),
\end{equation}
where $C_*>0$ is independent of the grid.

Apply the refinement rule above from any finite deterministic grid $\pi_0$, with exact solves and indicators, and write $N_k=\#\pi_k$.
For every $\tau>0$, there exists a first grid $\pi_{k_\tau}$ satisfying $C_{\rm rel}\ind(\pi_{k_\tau})\le\tau^2$, and
\begin{equation}\label{eq:first-tolerance}
 e_{\pi_{k_\tau}}\le\tau,\qquad
 N_{k_\tau}-N_0\le 2T
 \left(\frac{C_{\rm rel}C_*}{(\theta'-\theta)\tau^2}\right)^{1/\nu}.
\end{equation}
For an integer $B>N_0$, let $\pi_B^*$ be a grid with the smallest global indicator among all visited grids with $N_k\le B$, where the sequence is continued until the indicator vanishes or indefinitely.
Then
\begin{equation}\label{eq:record-rate}
 e_{\pi_B^*}\le\sqrt{C_{\rm rel}\ind(\pi_B^*)}\le
 \left(\frac{C_{\rm rel} C_*}{\theta'-\theta}\right)^{1/2}
 \left(\frac{2T}{B-N_0}\right)^{\nu/2}.
\end{equation}
The exponent $\nu/2$ is sharp: for each $\eta$, there exists a fixed equation satisfying the assumptions for which $e_\pi\ge c N^{-\nu/2}$ on every deterministic grid with $N$ intervals.
\end{theorem}

\begin{proof}
\emph{Step 1. Weighted indicator bound.}
Set
\[
 W_i^*=1+\E[|X_i|^2+|Y_i|^2+|Z_i|^2+|b_i|^2+|\sigma_i|^2+|f_i|^2].
\]
By the contraction estimate in Theorem~\ref{th:reliability}, the Euler fixed point has distance at most $D_\pi(\mathcal T_\pi 0,0)/(1-q)$ from zero.
The numerator is bounded uniformly in the grid by the data at the origin and $|x_0|$.
Linear growth therefore gives $\sum_i h_i W_i^*\le C$.
At elapsed time $s$ within $I_i$, the sum of the mean-square increments of the frozen states is bounded by $(s+s^2)W_i^*$.
By inserting $k(t,X_i,Y_i,Z_i)$ into the coefficient residual $R_t^k$ and using the spatial Lipschitz bound and Assumption~\ref{ass:time-modulus}, we obtain, for $k\in\{b,\sigma,f\}$,
\[
 \int_{I_i}\E|R_t^k|^2\,dt
 \le C(h_i^2+h_i^{1+2\eta})W_i^*
 \le C h_i^{1+\nu}W_i^*.
\]
Conditional orthogonality and Cauchy--Schwarz give
\[
 B_i+V_i\le\frac{T}{h_i}(\N{\mu_i}^2+V_i)
 \le T\int_{I_i}\E|R_t|^2\,dt,
\]
where we used $h_i\le T$.
Consequently,
\[
 B_i+V_i+G_i\le(T+h_i)\int_{I_i}\E|R_t|^2\,dt.
\]
Combining this estimate with the diffusion residual bound gives
\[
 \sum_i\frac{S_i-Q_i}{h_i^\nu}\le C\sum_i h_i W_i^*\le C.
\]
For the orthogonal increments, Lemma~\ref{lem:weighted-jumps} yields
\[
 \sum_i\frac{Q_i}{h_i^\nu}
 \le T^{1-\nu}\sum_i\frac{Q_i}{h_i}\le T^{1-\nu}C_Q.
\]
This proves the first inequality in~\eqref{eq:weighted-local-sum}.
The second follows from $h_i^\nu\le d^\nu$ on the intervals with $h_i\le d$.

\medskip
\emph{Step 2. Interval count.}
By maximality of the cutoff $\ell$, the intervals in the prefix strictly longer than $\ell$ carry less than $\theta\ind(\pi)$.
Since the full prefix carries at least $\theta'\ind(\pi)$, on every grid with $C_{\rm rel}\ind(\pi)>\tau^2$ we have
\[
 \frac{(\theta'-\theta)\tau^2}{C_{\rm rel}}
 <(\theta'-\theta)\ind(\pi)
 <\sum_{h_i\le\ell}S_i\le C_*\ell^\nu.
\]
Thus every interval bisected before the tolerance is reached has length at least $\ell>d$, where
\[
 d=\left(\frac{(\theta'-\theta)\tau^2}{C_{\rm rel}C_*}\right)^{1/\nu}.
\]
For an initial interval of length $L$, its full bisection tree contains fewer than $2L/d$ intervals of length greater than $d$: at depth $j$ there are $2^j$ intervals of length $L/2^j$, and we sum over $2^j<L/d$.
Summing over the initial intervals gives an upper bound $2T/d$ on the number of possible bisections before the tolerance is reached.
Each unsuccessful round bisects at least one interval, and each bisection increases the interval count by one.
Hence the tolerance is reached in finitely many rounds and $N_{k_\tau}-N_0\le2T/d$.
Reliability gives $e_{\pi_{k_\tau}}\le\tau$, proving~\eqref{eq:first-tolerance}.

\medskip
\emph{Step 3. Convergence rate.}
Taking $\tau$ equal to the right-hand side of~\eqref{eq:record-rate} places the first grid satisfying the tolerance within the interval budget $B$.
By definition, $\pi_B^*$ has a global indicator no larger than that of this grid.
Reliability then gives~\eqref{eq:record-rate}.
\medskip
\emph{Step 4. Sharpness.}
We give, for each $\eta$, a fixed equation for which every deterministic grid satisfies $e_\pi^2\ge c\sum_i h_i^{1+\nu}\ge cN^{-\nu}$.
Take $T=1$, $x_0=0$, scalar states, a two-dimensional Brownian motion, $g(x)=x$ and $\kappa=1/10$.
For $z=(z_1,z_2)$ let
\[
 b=-f=\kappa(\tanh x+\tanh y+\tanh z_1),\qquad
 \sigma(t,x,y,z)=(1+\kappa(x+y+z_1),\varphi(t)).
\]
Each separate spatial Lipschitz bound for $b,\sigma,f$ is $\kappa$, while $L_g=1$.
The rows of $\mathsf K$ are $(0.2,0.4)$ and $(1.1,0.2)$, with $\lambda=0.2$.
The continuous solution satisfies
\[
 Y_t=X_t,\qquad
 Z_t=\left(\frac{1+2\kappa X_t}{1-\kappa},\varphi(t)\right).
\]
Indeed the resulting forward equation has globally Lipschitz state coefficients, and $-f=b$ with $Z_t=\sigma(t,X_t,Y_t,Z_t)$ gives the backward equation.
For the lower bound, it suffices to estimate the integrated squared error of approximating $Z$ on each step by any square-integrable $\F_{t_i}$-measurable constant.

\emph{Case $1/2\le\eta\le1$.}
Set $\varphi=1$, which satisfies Assumption~\ref{ass:time-modulus}.
At $t=t_i+s$, the stochastic increment of $X$ has conditional mean zero and $L^2$ norm at least $\sqrt s$ by the second diffusion component.
The centered drift increment has norm at most $3\kappa s$.
Therefore
\[
 \N{X_t-\E_i X_t}\ge\sqrt s-3\kappa s\ge (1-3\kappa)\sqrt s .
\]
The first component of $Z$ therefore contributes at least $\tfrac12(2\kappa/(1-\kappa))^2(1-3\kappa)^2h_i^2$ to the integrated squared error by conditional projection.

\emph{Case $0<\eta<1/2$.}
Take $a=1024$ and $\varphi(t)=\sum_{j\ge0}a^{-j\eta}\sin(2\pi a^j t)$.
Splitting the sum of $a^{-j\eta}\min(2,2\pi a^j|t-u|)$ at $a^j|t-u|=1$ gives Assumption~\ref{ass:time-modulus}.
In $I_i$ choose a subinterval of length $l=a^{-k}\in(h_i/a,h_i]$, where $k\ge0$ is an integer.
Test $\varphi$ minus any constant against $\sin(2\pi a^k t)$ using the normalized integral (the integral divided by $l$) on this subinterval, which spans one period of the test.
Every higher frequency is an integer multiple of $a^k$, so its product with the test integrates to zero regardless of the left endpoint.
Frequency $k$ gives $l^\eta/2$.
The test has zero mean, so subtracting each lower mode's left value bounds their total contribution by
\[
 2\pi l\sum_{j<k}a^{j(1-\eta)}
 \le 2\pi l^\eta/(a^{1-\eta}-1)<l^\eta/4 .
\]
The normalized squared norm of the test is $1/2$.
Cauchy--Schwarz therefore gives integrated squared error at least $l^{1+2\eta}/8$ in the second control component, also for a random constant by applying the bound pathwise.
Using $l>h_i/a$ in the second case, we find that in both cases the squared error is bounded below by $c\sum_i h_i^{1+\nu}$.
By convexity and $\sum_i h_i=1$, this is at least $cN^{-\nu}$.
Taking square roots gives the claimed lower bound in Theorem~\ref{th:interval-count}.
\end{proof}

The constants in Lemma~\ref{lem:weighted-jumps} and Theorem~\ref{th:interval-count} are uniform for fixed dimensions and $T$, bounded initial data, coefficient values at the origin (including $g(0)$) and Lipschitz constants, provided $\lambda$ stays bounded away from zero.
For Theorem~\ref{th:interval-count}, we additionally fix $\eta$ and an upper bound on $H$.
No step ratio condition is required.

Uniform grids attain the same worst-case exponent by~\eqref{eq:weighted-local-sum}.
The grid $\pi_B^*$ can be selected without knowing $C_*$ or the true error.
The budget $B$ counts intervals on a single grid, not the cumulative cost of solving on successive grids.

\section{Rates on the current grid for fixed equations}\label{sec:fixed}

We now seek optimal Euler rates on every current grid for two nonlinear families.
Write $S_\pi(I_i)=S_i$ for the local indicator~\eqref{eq:budget} and $U_N$ for the uniform grid with $N$ intervals.
For a fixed equation~\eqref{eq:fbsde}, define
\[
 \best=\inf\{e_\pi:\pi\text{ is deterministic},\ \#\pi\le N\}.
\]
The infimum is taken over all deterministic grids, not only those obtainable by bisection.
We write $A\lesssim B$ if $A\le CB$ for a grid-independent constant $C$, and $A\asymp B$ if both $A\lesssim B$ and $B\lesssim A$ hold.
Unless stated otherwise, the constants may depend on the equation, the initial grid and the marking fractions.

With exact solves and indicators, we bisect the entire shortest prefix for $0<\theta'<1$ or apply the length cutoff of Section~\ref{sec:quantitative-bisection} for $0<\theta<\theta'<1$.
For both rules, the next lemma uses a fixed additive mass to bound the smallest earlier indicator.
A nonincreasing comparison quantity then gives the rate on the current grid.
Neither auxiliary quantity is needed by the algorithm.

\begin{lemma}[Counting with a fixed mass]\label{lem:mass}
Let $E_j=\ind(\pi_j)$, $N_j=\#\pi_j$, and let $S_j(I)$ be the local indicator on $I\in\pi_j$.
Suppose a fixed mass $m>0$ on the bisection trees has total mass one on $\pi_0$ and is additive under bisection.
Assume there are constants $\delta,C_m>0$ and $p>1$ such that
\[
 m(J)\ge\delta m(I)\quad\text{for either child $J$ of $I$},\qquad
 S_j(I)\le C_m m(I)^p\quad (I\in\pi_j).
\]
Fix $0<\theta'<1$ and stop at $E_j=0$.
Otherwise, order the intervals by decreasing local indicator and let the prefix be the shortest one whose indicator sum is at least $\theta'E_j$.
Choose any nonempty subset of this prefix, bisect each chosen interval once, and make no other splits.
For every visited $k\ge1$,
\begin{equation}\label{eq:mass-record}
 (N_k-N_0)^{p-1}\min_{j<k}E_j
 \le K_m:=\frac{C_m\delta^{1-p}}{1-\theta'} .
\end{equation}
If a nonnegative quantity $\mathcal A(\pi)$ is nonincreasing under subdivision and $E_j\asymp\mathcal A(\pi_j)$ uniformly in $j$, then $E_k\lesssim N_k^{1-p}$ for every visited grid.
\end{lemma}

\begin{proof}
Fix an interval $I$ bisected on round $j$, and let $\mathcal T$ consist of the last interval in the prefix and all intervals following it in the ordering.
By minimality of the prefix, $\sum_{J\in\mathcal T}S_j(J)>(1-\theta')E_j$.
Since $I$ belongs to the prefix, $S_j(J)\le S_j(I)$ for every $J\in\mathcal T$.
Hence
\[
 (1-\theta')E_j
 < C_m\sum_{J\in\mathcal T}\min\{m(J)^p,m(I)^p\}
 \le C_m m(I)^{p-1}\sum_{J\in\mathcal T}m(J)
 \le C_m m(I)^{p-1}.
\]
Every interval in $\pi_k$ that does not belong to $\pi_0$ was created by a bisection at some round $j<k$.
Its mass is therefore at least $\delta[(1-\theta')\min_{j<k}E_j/C_m]^{1/(p-1)}$.
There are at least $N_k-N_0$ such intervals, whose total mass is at most one.
This proves~\eqref{eq:mass-record}.

If $c_1\mathcal A(\pi_j)\le E_j\le c_2\mathcal A(\pi_j)$ for constants $c_1,c_2>0$, then monotonicity of $\mathcal A$ gives $E_k\le(c_2/c_1)E_j$ for every $j<k$.
Combining this with \eqref{eq:mass-record} yields $E_k\lesssim N_k^{1-p}$ for $N_k\ge2N_0$.
For $N_k<2N_0$, use $E_k\le C_m\sum_{I\in\pi_k}m(I)^p\le C_m$ and increase the constant.
\end{proof}

Even without $\mathcal A$, applying~\eqref{eq:mass-record} at the first $N_k>B$ bounds the minimum earlier indicator by $K_m(B+1-N_0)^{1-p}$ for integers $B\ge N_0$.
If refinement stops before exceeding $B$, the terminal indicator is zero.

\subsection{Power-law time dependence with deterministic control}

Consider scalar variables, $T=1$, $x_0=0$, $g(x)=x$, $\kappa=1/10$, $0<\eta\le1$, and
\[
 b=-f=\kappa(\tanh x+\tanh y+\tanh z),\qquad
 \sigma(t,x,y,z)=t^\eta+\kappa\tanh z .
\]
This nonlinear family has a deterministic control and zero orthogonal backward increments on every grid.
It isolates the effect of the power-law time dependence of the diffusion.

\begin{proposition}[Power-law time dependence]\label{prop:gain}
For this family, start from any fixed finite deterministic grid and apply either of the refinement rules specified above.
On every visited grid $\pi_k$ with $N_k=\#\pi_k$,
\begin{equation}\label{eq:gain-adaptive}
 e_{\pi_k}\asymp \ind(\pi_k)^{1/2}\asymp N_k^{-1}\asymp e_{N_k}^{\mathrm{best}}.
\end{equation}
On uniform grids,
\begin{equation}\label{eq:gain-uniform}
 e_{U_N}\asymp
 \begin{cases}
 N^{-1/2-\eta},&0<\eta<1/2,\\
 N^{-1}\sqrt{\log(1+N)},&\eta=1/2,\\
 N^{-1},&1/2<\eta\le1 .
 \end{cases}
\end{equation}
The comparison constants may depend on $\eta$, the marking fractions and the initial grid, but not on $k$ or $N$.
\end{proposition}

\begin{proof}
\emph{Step 1. Identifying the control.}
The rows of $\mathsf K$ are $(0.1,0.3)$ and $(1.1,0.2)$, so $\det(I-\mathsf K)=0.39$ and the stability condition holds.
The inverse $F$ of $z\mapsto z-\kappa\tanh z$ satisfies $1\le F'\le(1-\kappa)^{-1}$.
Set $Y=X$ and $Z_t=F(t^\eta)$.
The forward equation then has Lipschitz drift in $X$ and diffusion $Z_t$.
Since $-f=b$ and $g(x)=x$, it also satisfies the backward equation.
Similarly, set $Y_i=X_i$ and $Z_i=F(t_i^\eta)$ in the discrete system.
The forward update gives $\E_iY_{i+1}=X_i+h_i b_i$ and $\E_i[Y_{i+1}\Delta W_i]=h_i Z_i$, which verify the backward updates.
Uniqueness identifies both solutions.
In particular, $Y_{i+1}=\E_iY_{i+1}+Z_i\Delta W_i$, so $Q_i=0$.

\emph{Step 2. Comparing the indicator with an additive mass.}
For $I=[a,r)$ of length $h$, set
\[
 D(I)=\int_a^r(t^\eta-a^\eta)^2\,dt,\qquad
 m(I)=r^\rho-a^\rho,\qquad \rho=(1+2\eta)/3.
\]
The mass $m$ is additive and has total mass one.
For $0<p\le1$, concavity and $(a/r)^p\ge a/r$ give $p h r^{p-1}\le r^p-a^p\le h r^{p-1}$.
Using this with $p=\eta,\rho$ and integrating the bounds $\eta r^{\eta-1}(t-a)\le t^\eta-a^\eta\le r^\eta-a^\eta$, we obtain
\[
 \tfrac{\eta^2}{3}h^3r^{2\eta-2}\le D(I)
 \le h^3r^{2\eta-2}\asymp m(I)^3.
\]
On $I=I_i$, the diffusion residual gives $D_i^\sigma=D(I)$.
The frozen states coincide.
Their common increment over time $s$ has conditional mean $s b_i$ and conditional second moment $s^2 b_i^2+s Z_i^2\le Cs$, since $b_i$ is bounded and $|Z_i|\le F(1)$.
Only the state arguments of $\tanh$ vary in the drift and driver residuals.
Taylor's formula with bounded second derivative gives $|\E_i R_{a+s}|\le Cs$ and $\E_i|R_{a+s}|^2\le Cs$ for $R=(R^b,R^f)$.
Thus $|\mu_i|\le Ch^2$, $B_i\le Ch^3$ and $V_i\le G_i\le Ch^3$.
Since $h^3\le h^3r^{2\eta-2}$, all the other terms in $S_i$ are bounded by a constant multiple of $D(I)$.
Moreover, $F'\ge1$ bounds the integrated squared control error below by $\sum_{I\in\pi}D(I)$, while~\eqref{eq:upper} gives the upper bound.
Consequently,
\begin{equation}\label{eq:gain-measure}
 S_\pi(I)\asymp m(I)^3,\qquad
 e_\pi^2\asymp\ind(\pi)\asymp \mathcal A(\pi):=\sum_{I\in\pi}m(I)^3 .
\end{equation}
On $U_N$, the sum of $D(I)$ is comparable to $N^{-1-2\eta}\sum_{j=1}^N j^{2\eta-2}$.
The three regimes of this power sum give~\eqref{eq:gain-uniform}.

\emph{Step 3. The current-grid rate and its optimality.}
Either child of $I=[a,r)$ has mass at least $\rho(h/2)r^{\rho-1}\ge(\rho/2)m(I)$.
Additivity implies that $\mathcal A$ is nonincreasing under subdivision.
Lemma~\ref{lem:mass} with $p=3$ gives $\ind(\pi_k)\lesssim N_k^{-2}$.
Conversely, convexity and the unit total mass give $\mathcal A(\pi)\ge(\#\pi)^{-2}$ on every deterministic grid.
Combining these estimates with~\eqref{eq:gain-measure} proves~\eqref{eq:gain-adaptive}.
\end{proof}

Thus adaptive refinement improves the strong convergence exponent when $0<\eta<1/2$, removes the logarithmic factor when $\eta=1/2$, and attains the same exponent as uniform grids when $\eta>1/2$.

\subsection{Oscillatory time dependence with random control}\label{sec:rotation}

The next family has a control with random direction and deterministic magnitude.
The direction limits the attainable order on deterministic grids, while oscillations in the magnitude can further reduce the order on uniform grids.

Take $T=1$, $x_0=0$, scalar $X,W$, and two-dimensional $Y,Z$.
Write $\RR(v)$ for planar rotation through angle $v$, $J=\RR(\pi/2)$, and $u_j(x)=\RR(4x)e_j$, where $e_j$ are the coordinate vectors.
Let $\Pi$ be the Euclidean projection onto the closed disk of radius two.
Define $P=u_1(x)^{\top}\Pi y$, $H=u_2(x)^{\top}\Pi z$, and
\begin{equation}\label{eq:data}
 \begin{aligned}
 b&=\beta(2P+H), &\sigma&=1+\eps\varphi(t)+\beta(P+2H),\\
 f&=\gamma(u_1(x)+y+z), &g(x)&=A u_1(x),\\
 \beta&=1/96,\quad \gamma=1/16, & A&=1/4,\quad 0\le\eps\le1/32 .
 \end{aligned}
\end{equation}
Fix $0<\alpha\le1$ and a nonconstant real analytic $2\pi$-periodic function $\chi$ with $\|\chi\|_\infty\le1$.
Set $\varphi(0)=0$ and $\varphi(t)=t^\alpha\chi(1/t)$ for $t>0$.

Nonexpansiveness of $\Pi$, its range bound and $|u_j'|=4$ give the following componentwise spatial Lipschitz bounds and stability matrix:
\[
 \begin{array}{c|ccc}
 &x&y&z\\ \hline
 b&1/4&2\beta&\beta\\
 \sigma&1/4&\beta&2\beta\\
 f&1/4&\gamma&\gamma
 \end{array}
 \qquad L_g=1,\quad
 \mathsf K=\begin{pmatrix}1/2&1/16\\5/4&1/8\end{pmatrix},
 \quad\det(I-\mathsf K)=23/64 .
\]
Both diagonal entries are less than one.
The coefficients are bounded at the origin and continuous in time.
Thus Assumptions \ref{ass:coefficients} and~\ref{ass:stability} hold.

The time profile satisfies $|\varphi(t)|\le t^\alpha$ and $|\varphi'(t)|\le Ct^{\alpha-2}$ for $t>0$.
For $0\le s<t\le1$, write $d=t-s$.
If $s\le\sqrt d$, then $t\le2\sqrt d$ and the amplitude bound gives $|\varphi(t)-\varphi(s)|\le Cd^{\alpha/2}$.
Otherwise the derivative bound gives $|\varphi(t)-\varphi(s)|\le Cd s^{\alpha-2}\le Cd^{\alpha/2}$.
Hence $\varphi$ is globally $\alpha/2$-H\"older continuous.
For $\eps>0$ this exponent is sharp for the diffusion: choose $u,v$ with $\chi(u)\ne\chi(v)$.
The times $(2\pi n+u)^{-1}$ and $(2\pi n+v)^{-1}$ differ by order $n^{-2}$, whereas their profile values differ by order $n^{-\alpha}$.
Thus the general worst-case rate from Theorem~\ref{th:interval-count} has exponent only $\alpha/2$ for this example.

For $I=[a,r)$ of length $h$, define two squared approximation errors,
\[
 D_\varphi(I)=\int_I|\varphi(t)-\varphi(a)|^2\dd t,\qquad
 \Var_I(\varphi)=\inf_{c\in\R}\int_I|\varphi(t)-c|^2\dd t.
\]
The indicator uses the left-endpoint error $D_\varphi(I)$, while the control lower bound involves the best constant approximation error $\Var_I(\varphi)$.

\begin{lemma}[Control variation and local indicators]\label{lem:rot-control}
For~\eqref{eq:data}, on every deterministic grid and every $I=I_i$,
\begin{align}
 \int_I\E|Z_t-L|^2\dd t&\gtrsim h^2+\eps^2\Var_I(\varphi)
 \quad\text{for all }L\in L^2(\F_a;\R^2),\label{eq:rot-control}\\
 Q_i&\asymp h^2,\qquad
 S_\pi(I)\asymp h^2+\eps^2D_\varphi(I).\label{eq:rot-score}
\end{align}
The constants are uniform over grids and $0\le\eps\le1/32$.
\end{lemma}

The proof in Appendix~\ref{app:rotation} represents the control as $Z_t=\RR(4X_t)w(t)$ for a deterministic vector $w(t)$.
The conditional variance of the rotation yields the $h^2$ term, while the variation of $|w|$ gives the contribution of the time profile.
A corresponding representation of the discrete solution gives $Q_i\asymp h_i^2$.

\begin{lemma}[Comparison uniform in the phase]\label{lem:shape}
Let $\varphi$ be the profile defined above.
For $I=[a,r)$ of length $h>0$, set $d=h/r^2$ and $\osc_I\varphi=\sup_{u,v\in I}|\varphi(u)-\varphi(v)|$.
Then
\begin{equation}\label{eq:shape}
 \Var_I(\varphi)\le D_\varphi(I)\le h(\osc_I\varphi)^2
 \lesssim\Var_I(\varphi).
\end{equation}
For any fixed $d_0>0$, if $d\ge d_0$, then $\Var_I(\varphi)\gtrsim_{d_0}h r^{2\alpha}$.
\end{lemma}

Appendix~\ref{app:phase} proves the lemma by changing variables to the phase $1/t$.
Uniformity in the phase is needed because the derivative of the profile may vanish at particular phases.

\begin{theorem}[Rates with nonzero orthogonal increments]\label{th:rotation}
For~\eqref{eq:data}, start from any fixed finite deterministic grid and apply either of the refinement rules specified above.
On every visited grid $\pi_k$ and on uniform grids, respectively,
\begin{align}
 e_{\pi_k}&\asymp\ind(\pi_k)^{1/2}\asymp N_k^{-1/2}
 \asymp e_{N_k}^{\mathrm{best}},\label{eq:rot-adaptive}\\
 e_{U_N}^2&\asymp\ind(U_N)\asymp N^{-1}+\eps^2 N^{-\alpha-1/2}.
 \label{eq:rot-uniform}
\end{align}
On every deterministic grid, $Q_i\asymp h_i^2$.
Along the adaptive sequence, the orthogonal backward increments account for a uniformly positive fraction of the global indicator:
\[
 \inf_k\frac{\sum_i Q_i}{\ind(\pi_k)}>0,
\]
where the sum is evaluated on $\pi_k$.
The comparison constants are uniform in $0\le\eps\le1/32$ for fixed $\alpha,\chi$, initial grid and marking fractions.
\end{theorem}

\begin{proof}
\emph{Step 1. Comparison with a nonincreasing quantity.}
Define $\pot(\pi)=\sum_{I\in\pi}(|I|^2+\eps^2\Var_I(\varphi))$.
Applying~\eqref{eq:rot-control} with $L=Z_i$ and using Theorem~\ref{th:reliability}, \eqref{eq:rot-score} and Lemma~\ref{lem:shape}, we obtain
\begin{equation}\label{eq:rot-comparison}
 \pot(\pi)\lesssim\sum_i\int_{I_i}\E|Z_t-Z_i|^2\dd t
 \le e_\pi^2\le C_{\rm rel}\ind(\pi)\lesssim\pot(\pi).
\end{equation}
Both terms in $\pot$ are nonincreasing under subdivision: squared lengths decrease, and fitting a separate constant on each child cannot increase the total squared approximation error.
Thus the global indicator is uniformly comparable to a nonincreasing quantity, even though the local indicators on unchanged intervals may change after a new solve.

\emph{Step 2. A mass bound and the adaptive rate.}
For $I=[a,r)$, set $m(I)=r^\alpha-a^\alpha$.
This mass is additive with total mass one, and concavity gives $\alpha h r^{\alpha-1}\le m(I)\le h r^{\alpha-1}$.
As in the previous example, each child has mass at least $\delta m(I)$ with $\delta=\alpha/2$.
For $h\le a$, the amplitude and derivative bounds give
\[
 D_\varphi(I)\lesssim h\min\{a^{2\alpha},h^2a^{2\alpha-4}\}
 \le h^2a^{2\alpha-2}\lesssim m(I)^2,
\]
where the second inequality uses the geometric mean of the two bounds and the last uses $r\le2a$.
For $h>a$, use $m(I)\ge(1-2^{-\alpha})r^\alpha$ and $D_\varphi(I)\le4hr^{2\alpha}\lesssim m(I)^2$.
Since $h\le m(I)/\alpha$, \eqref{eq:rot-score} yields
\[
 S_\pi(I)\le C m(I)^2 .
\]
A reverse bound in terms of this mass need not hold.
On $I=[0,r)$, $S_\pi(I)/m(I)^2\le C(r^{2-2\alpha}+\eps^2 r)$, which tends to zero for $\alpha<1$.
Only the upper mass bound is required in Lemma~\ref{lem:mass}.
Applying that lemma with $p=2$ and using \eqref{eq:rot-comparison} gives $\ind(\pi_k)\lesssim N_k^{-1}$.
On every deterministic grid with $N$ intervals, \eqref{eq:rot-comparison} also gives $e_\pi^2\gtrsim\sum_i h_i^2\ge1/N$.
Thus $cN_k^{-1/2}\le e_{N_k}^{\mathrm{best}}\le e_{\pi_k}\lesssim N_k^{-1/2}$, proving~\eqref{eq:rot-adaptive}.
The bound $\sum_i Q_i\gtrsim\sum_i h_i^2\ge1/N_k$ and the indicator upper bound give the asserted positive fraction.

\emph{Step 3. Uniform-grid rates.}
Write $h=1/N$ and $U_N=\{0,h,\ldots,1\}$.
All intervals starting at $a<\sqrt h$ lie in $[0,2\sqrt h]$.
Their total length is at most $2\sqrt h$, and $|\varphi|\le(2\sqrt h)^\alpha$ on them.
Their total $D_\varphi$ is therefore $O(h^{\alpha+1/2})$.
On the remaining intervals, $r=a+h\le2a$.
Using the derivative bound and $0<\alpha\le1$,
\[
 \sum_{a\ge\sqrt h}D_\varphi([a,a+h))
 \lesssim\sum_{a\ge\sqrt h}h^3 a^{2\alpha-4}
 \lesssim h^2\int_{\sqrt h}^{1}t^{2\alpha-4}\dd t
 \lesssim h^{\alpha+1/2}
\]
for sufficiently small $h$.
Together with $\sum_i h_i^2=h$, \eqref{eq:rot-score} gives the upper estimate for $\ind(U_N)$.

For small $h$, there are $\asymp h^{-1/2}$ intervals with right endpoint $r\in[\sqrt h,2\sqrt h]$.
Each satisfies $1/4\le h/r^2\le1$.
Lemma~\ref{lem:shape} gives $\Var_I(\varphi)\gtrsim h r^{2\alpha}\ge h^{1+\alpha}$.
Hence
\[
 \sum_{I\in U_N}\Var_I(\varphi)\gtrsim h^{\alpha+1/2}.
\]
Using $\sum_i h_i^2=h$ again, \eqref{eq:rot-comparison} proves \eqref{eq:rot-uniform}.
The finitely many remaining counts are covered by adjusting the constants, using the $h$ term and boundedness of $\varphi$.
\end{proof}

For fixed $\eps>0$, the uniform-grid order $\min(1/2,1/4+\alpha/2)$ falls below the adaptive order $1/2$ precisely when $0<\alpha<1/2$.
For example, $\alpha=1/4$ and $\chi=\sin$ give uniform order $3/8$.
At $\eps=0$, both orders are $1/2$.
Estimate~\eqref{eq:rot-uniform} does not specify when the improvement becomes observable.

\paragraph{Source of the rate improvement.}
The prescribed grid $t_i=(i/N)^{1/\alpha}$ also attains order $1/2$ by equalizing the mass $m$.
The adaptive rule needs no prior knowledge of this grading.
Rotational symmetry makes the forward coefficients deterministic along the solution even though both feedback coordinates are active.
Setting $\beta=\gamma=0$ in~\eqref{eq:data} leaves the rates unchanged (Appendix~\ref{app:rotation}), identifying the oscillatory profile as the source of the gain.

\paragraph{Role of the prefix fraction.}
Both families have positive indicators on every interval.
Starting from a uniform grid with $\theta'=1$ therefore gives uniform refinement at every round, with or without the length cutoff.
The same can occur with varying fractions $\theta'_j<1$: set $\theta=1/4$ and $\theta'_j=1-\min_I S_j(I)/(2E_j)$.
Omitting even the interval with the smallest indicator fails to meet the prefix target.
Since all lengths are equal, the cutoff retains every interval, so uniform refinement continues and $1-\theta'_j\le1/(2N_j)\to0$.
Lemma~\ref{lem:mass} requires a fixed gap $1-\theta'>0$ for its rate estimate.
The gap $\theta'-\theta$ in Theorem~\ref{th:interval-count} serves a different purpose: it allows short intervals to be discarded.

\paragraph{Marking by orthogonal increments alone.}
For~\eqref{eq:data}, fix $0<\theta'<1$ and apply the prefix rule using only $Q_i$ as local indicators.
Since $Q_i\asymp h_i^2$, the split-length bound in the proof of Lemma~\ref{lem:mass}, with $m(I)=|I|$ and $p=2$, gives $|I|\gtrsim\sum_i Q_i\gtrsim1/N_j$ for every interval $I$ bisected on round $j$.
Every new interval has half its parent's length.
Consequently, on a current grid with $N$ intervals, every interval has length at least $c'/N$, including surviving initial intervals after reducing $c'$ if needed.

Set $\ell=1/N$.
On intervals meeting $[\sqrt\ell,2\sqrt\ell]$ for large $N$, either $r\le4\sqrt\ell$, in which case $h/r^2\ge c'/16$, or $r>4\sqrt\ell$, in which case $a\le2\sqrt\ell<r/2$ and hence $h/r^2\ge1/(2r)\ge1/2$.
Lemma~\ref{lem:shape} then gives $\Var_I(\varphi)\gtrsim h\ell^\alpha$ on these intervals, since $r\ge\sqrt\ell$.
They cover a total length of at least $\sqrt\ell$.
Summing~\eqref{eq:rot-control} yields $e_\pi^2\gtrsim\eps^2 N^{-\alpha-1/2}$.
Thus, for fixed $\eps>0$ and $0<\alpha<1/2$, marking by $Q_i$ alone cannot attain the optimal strong order $1/2$ in~\eqref{eq:rot-adaptive}.

\section{Convergence with inexact solves and indicators}\label{sec:inexact}

An inexact solve perturbs the Euler solution and its indicators.
Quadrature or sampling can further affect marking.
We give separate conditions for qualitative convergence of the exact Euler solutions and the supplied approximations.
For related stopping criteria in adaptive finite element methods, see~\cite{bfmps}.

\subsection{Solver defects and indicator perturbations}

On a fixed deterministic grid, let $(\tilde X_i,\tilde Y_i,\tilde Z_i)$ be a square-integrable adapted approximation to~\eqref{eq:scheme} on the same Brownian space.
Write $\tilde e_\pi$ for its strong error relative to the continuous solution, defined as in~\eqref{eq:error}.
For $k\in\{b,\sigma,f\}$, set $\tilde k_i=k(t_i,\tilde X_i,\tilde Y_i,\tilde Z_i)$ and define
\begin{align*}
 d_j^x
 &=\tilde X_j-x_0
   -\sum_{i<j}(h_i\tilde b_i+\tilde\sigma_i\Delta W_i),
 &
 d^g&=\tilde Y_N-g(\tilde X_N),\\
 d_i^y
 &=\tilde Y_i-\E_i[\tilde Y_{i+1}]-h_i\tilde f_i,
 &
 \zeta_i&=h_i^{-1}\E_i[
 \tilde Y_{i+1}\Delta W_i^\top].
\end{align*}
The first three quantities are the cumulative forward defect, the terminal defect and the one-step backward defect, respectively.
By~\eqref{eq:control-projection}, $\zeta_i=z_i(\tilde Y_{i+1})$ is the projected control, so $\tilde Z_i-\zeta_i$ is the control defect.
All conditional expectations in these definitions are exact.
Extend $\tilde Z$ and $\zeta$ as step processes.
For $0\le j\le N$, set $D_j=d^g+\sum_{i=j}^{N-1}d_i^y$ and choose nonnegative bounds
\begin{equation}\label{eq:defects}
 \delta_X\geq\max_j\N{d_j^x},
 \qquad
 \delta_Y\geq\max_j\N{D_j},
 \qquad
 \delta_Z\geq\Hn{\tilde Z-\zeta}.
\end{equation}
The bound on $D_j$ is taken before conditioning at $t_j$; for example, $\delta_Y=\N{d^g}+\sum_i\N{d_i^y}$ suffices.

Construct the frozen extensions $X^*,Y^*$ from the supplied nodal values using $\tilde b_i,\tilde\sigma_i,-\tilde f_i$ and $\tilde Z_i$, with $X_T^*=\tilde X_N$ and $Y_T^*=\tilde Y_N$.
On $I_i$, set $\tilde R_t^k=k(t,X_t^*,Y_t^*,\tilde Z_i)-\tilde k_i$.
To preserve conditional orthogonality, define the orthogonal backward increment using the projected control rather than $\tilde Z_i$:
\[
 \tilde\xi_i=\tilde Y_{i+1}-\E_i[\tilde Y_{i+1}]-\zeta_i\Delta W_i,
 \qquad \tilde Q_i=\N{\tilde\xi_i}^2.
\]
Then $\E_i[\tilde\xi_i]=0$ and $\E_i[\tilde\xi_i\Delta W_i^\top]=0$.
In contrast, the full jump of the backward extension is
\[
 \tilde Y_{i+1}-Y^*_{t_{i+1}-}
 =\tilde\xi_i+(\zeta_i-\tilde Z_i)\Delta W_i-d_i^y.
\]
The three terms are pairwise orthogonal in $L^2(\mathbb P)$, since $\zeta_i-\tilde Z_i$ and $d_i^y$ are $\F_{t_i}$-measurable and $\tilde\xi_i$ is conditionally orthogonal to constants and $\Delta W_i$.
Using the full jump in place of $\tilde\xi_i$ would therefore add $h_i\N{\zeta_i-\tilde Z_i}^2+\N{d_i^y}^2$ to $\tilde Q_i$.

Let $\tilde S_i$ denote the indicator~\eqref{eq:budget} evaluated exactly with $\tilde R^k$ and $\tilde Q_i$.
Write $s_i=\sqrt{S_i}$ and $\tilde s_i=\sqrt{\tilde S_i}$ for the exact and supplied solutions, respectively, and $\hat s_i\ge0$ for the numerical estimate used in marking.

\begin{lemma}[Perturbation of indicator square roots]\label{lem:perturb}
Under Assumptions~\ref{ass:coefficients} and~\ref{ass:stability}, set
\[
 \binom{u}{w}=(I-\mathsf K)^{-1}\binom{\delta_X}{\delta_Y+\delta_Z},
 \qquad r=(u^2+2w^2)^{1/2}.
\]
The squared strong distance between the supplied approximation and the exact Euler solution satisfies
\[
 \max_{0\le j\le N}\E\big[|\tilde X_j-X_j|^2+|\tilde Y_j-Y_j|^2\big]
       +\Hn{\tilde Z-Z^\pi}^2\le r^2.
\]
For the explicit bound $\Lambda$ defined in~\eqref{eq:indicator-radius},
\begin{equation}\label{eq:perturb}
 \|\tilde s-s\|_{\ell^2}\le\Lambda\le Cr,
\end{equation}
where $C$ is independent of the grid.
\end{lemma}

For $u,w$ from Lemma~\ref{lem:perturb} and $k\in\{b,\sigma,f\}$, define $D_k^*$ for the sampled coefficient differences, $X_*,Y_*$ for the frozen state differences, and $R_k^*$ for the coefficient residual differences:
\begin{align*}
 D_k^*
 &=\sqrt T(L_{kx}u+L_{ky}w)+L_{kz}w,\\
 X_*
 &=\sqrt T\,u+\frac{T}{\sqrt3}D_b^*
   +\sqrt{\frac{T}{2}}D_\sigma^*,\\
 Y_*
 &=\sqrt T\,w+\frac{T}{\sqrt3}D_f^*
   +\sqrt{\frac{T}{2}}w,\\
 R_k^*
 &=D_k^*+L_{kx}X_*+L_{ky}Y_*+L_{kz}w.
\end{align*}
The explicit bound $\Lambda\ge0$ in~\eqref{eq:perturb} is defined by
\begin{equation}\label{eq:indicator-radius}
 \Lambda^2=(T+h_\pi)\big[(R_b^*)^2+(R_f^*)^2\big]
             +(R_\sigma^*)^2+(w-\delta_Z)^2 .
\end{equation}

Appendix~\ref{app:perturb-proof} derives the bound by propagating the defects through $\mathsf K$ and comparing the frozen extensions.
For example, if $\delta_X,\N{d^g}\le\varepsilon$, $\N{d_i^y}\le(h_i/T)\varepsilon$ and $\N{\tilde Z_i-\zeta_i}\le\varepsilon/\sqrt T$ on every interval, then $\delta_Y=2\varepsilon$ and $\delta_Z=\varepsilon$ are admissible in~\eqref{eq:defects}.
Consequently, $r+\Lambda\le C\varepsilon$ uniformly over the grids.

\subsection{Convergence under inexact marking}

For any nonempty set of intervals, the squared $\ell^2$ norm of the restricted vector $s$ is the sum of their indicators, and its squared $\ell^\infty$ norm is their maximum.
Thus the marking fraction $\theta$ in Assumption~\ref{ass:mark} corresponds to $\sqrt\theta$ in either norm.

For $p\in\{2,\infty\}$, suppose the numerical evaluation error satisfies $\|\hat s-\tilde s\|_{\ell^p}\le\epsilon_p$.
By~\eqref{eq:perturb} and $\|\cdot\|_{\ell^\infty}\le\|\cdot\|_{\ell^2}$,
\[
 \|\hat s-s\|_{\ell^p}
 \le\|\hat s-\tilde s\|_{\ell^p}+\|\tilde s-s\|_{\ell^p}
 \le\epsilon_p+\Lambda.
\]
Thus $\delta(p)=\epsilon_p+\Lambda$ bounds the combined error.
For instance, $|\hat s_i^2-\tilde S_i|\le b_i^{\rm err}$ implies $|\hat s_i-\tilde s_i|^2\le b_i^{\rm err}$, so one may take $\epsilon_2=(\sum_i b_i^{\rm err})^{1/2}$ and $\epsilon_\infty=(\max_i b_i^{\rm err})^{1/2}$.
Alternatively, enclosures of the exact indicators $S_i$ give $\delta(p)$ directly.

On each grid $\pi_n$ of Section~\ref{sec:adaptive}, let $s^{(n)}$ and $\hat s^{(n)}$ denote the exact and numerical vectors, respectively, with $s^{(n)}(I)=\sqrt{S_n(I)}$ for $I\in\pi_n$.
Let $r_n$ be the solver error bound from Lemma~\ref{lem:perturb}.
Choose $p_n=2$ for bulk marking or $p_n=\infty$ for maximum marking.
Given a nonempty marked set $\mathcal M_n$, define $m_n$ and choose a nonnegative error bound $\delta_n$ such that
\[
 m_n=\|\hat s^{(n)}|_{\mathcal M_n}\|_{\ell^{p_n}},\qquad
 \|\hat s^{(n)}-s^{(n)}\|_{\ell^{p_n}}\le\delta_n.
\]

\begin{assumption}[Marking with approximate indicators]\label{ass:inexact}
Fix $0<\theta\le1$ and $0\le\kappa<1$.
On infinitely many selected rounds $n$, every interval of $\mathcal M_n$ is bisected and
\[
 m_n\ge\sqrt{\theta}\,\|\hat s^{(n)}\|_{\ell^{p_n}},\qquad
 \delta_n\le\kappa m_n+a_n,
\]
where $a_n\ge0$ tends to zero along these rounds.
\end{assumption}

\begin{assumption}[Joint accuracy]\label{ass:joint}
On the selected rounds of Assumption~\ref{ass:inexact}, the same parameters and allowances satisfy the stronger bound
\[
 \delta_n+r_n\le\kappa m_n+a_n.
\]
\end{assumption}

Assumption~\ref{ass:joint} also controls the solver error.
Neither condition is required on intervening rounds.

\begin{theorem}[Convergence under inexact marking]\label{th:inexact}
Let $(\pi_n)$ be a sequence of deterministic nested bisection grids as in Section~\ref{sec:adaptive}, and suppose Assumptions~\ref{ass:coefficients}--\ref{ass:time} and~\ref{ass:inexact} hold.
Then
\[
 \ind(\pi_n)\longrightarrow0,\qquad e_{\pi_n}\longrightarrow0
\]
along the entire sequence, where $\ind(\pi_n)$ and $e_{\pi_n}$ refer to the exact Euler solutions.
Along every subsequence on which $r_n\to0$, the supplied approximations satisfy $\tilde e_{\pi_n}\to0$.
If Assumption~\ref{ass:joint} also holds, then $\delta_n+r_n\to0$ and $\tilde e_{\pi_n}\to0$ along the selected rounds.
\end{theorem}

\begin{proof}
Every interval marked on a selected round is removed by bisection.
The initial bisection trees contain only finitely many intervals above any positive length threshold, so the maximum marked length tends to zero along the selected rounds.
Estimate~\eqref{eq:local-decay} of Theorem~\ref{th:adaptive} requires only Assumptions~\ref{ass:coefficients}--\ref{ass:time} and nested bisection.
Applying it to $\mathcal M_n$ gives, for either choice of $p_n$,
\[
 m_n^{\rm E}:=\|s^{(n)}|_{\mathcal M_n}\|_{\ell^{p_n}}
 \le\Big(\sum_{I\in\mathcal M_n}S_n(I)\Big)^{1/2}\longrightarrow0.
\]
Along the selected rounds, restriction to $\mathcal M_n$ cannot increase the error norm, so Assumption~\ref{ass:inexact} gives
\[
 m_n\le m_n^{\rm E}+\delta_n\le m_n^{\rm E}+\kappa m_n+a_n.
\]
Since $\kappa<1$, $m_n\le(m_n^{\rm E}+a_n)/(1-\kappa)\to0$ along these rounds.
The marking condition on the whole grid yields
\[
 \|s^{(n)}\|_{\ell^{p_n}}
 \le\|\hat s^{(n)}\|_{\ell^{p_n}}+\delta_n
 \le(\theta^{-1/2}+\kappa)m_n+a_n\longrightarrow0.
\]
When $p_n=\infty$, this estimate does not by itself control the sum of the indicators, since the number of intervals may grow.
Instead, for each persistent interval $I$, we have $\sqrt{S_n(I)}\le\|s^{(n)}\|_{\ell^{p_n}}$ on all sufficiently late selected rounds.
The limit $S_\infty(I)$ exists by Theorem~\ref{th:adaptive}, so $S_\infty(I)=0$.
The persistent-interval identity~\eqref{eq:persistent-limit} and reliability~\eqref{eq:upper} give $\ind(\pi_n)\to0$ and $e_{\pi_n}\to0$ along the entire sequence.

By Lemma~\ref{lem:perturb} and the triangle inequality, $\tilde e_{\pi_n}\le e_{\pi_n}+r_n$.
Thus the supplied approximations converge along any subsequence with $r_n\to0$.
Under Assumption~\ref{ass:joint}, on the selected rounds,
\[
 0\le\delta_n+r_n\le\kappa m_n+a_n\longrightarrow0,
\]
which also gives $\tilde e_{\pi_n}\to0$ on these rounds.
\end{proof}

Convergence of the supplied approximations on the entire sequence cannot be inferred from Assumption~\ref{ass:joint} alone.
For zero initial and terminal data and zero coefficients, mark and bisect all intervals at every round.
Set $\tilde X=\tilde Z=0$ and take $\tilde Y$ identically zero on even rounds and identically one on odd rounds.
With exact evaluation of the indicators, $s^{(n)}=\tilde s^{(n)}=\hat s^{(n)}=0$ on every round, since all coefficient residuals and orthogonal backward increments vanish.
On even rounds, Assumptions~\ref{ass:inexact} and~\ref{ass:joint} hold with $\delta_n=r_n=m_n=a_n=0$.
On odd rounds, however, the terminal defect has unit norm and $\tilde e_{\pi_n}=1$.

If $\delta_n+r_n$ can be made arbitrarily small on each grid, positive allowances $a_n\downarrow0$ make the joint accuracy condition attainable.
One may condition on external randomness independent of the Brownian path, provided the resulting grids are deterministic, the approximations remain adapted on the Brownian space, and the bounds hold simultaneously over all decisions.

\section{Conclusions}\label{sec:discussion}

Assumptions~\ref{ass:coefficients} and~\ref{ass:stability} ensure reliability on every deterministic grid.
Under the additional time continuity of Assumption~\ref{ass:time}, only persistent intervals contribute to the limiting indicator on nested bisection grids.
Bulk or maximum marking with a fixed positive fraction on infinitely many rounds eliminates these contributions and ensures strong convergence.

For $\eta$-H\"older time dependence, bulk marking with a length cutoff matches the sharp worst-case strong error rate $B^{-\min(1/2,\eta)}$ of uniform grids.
The guarantee applies to the grid $\pi_B^*$ with the smallest indicator among those visited with at most $B$ intervals.
For two nonlinear families, a nonincreasing comparison quantity gives optimal Euler rates on every current grid with a fixed prefix fraction below one.

It remains open whether the general rate holds on the current grid and whether it holds on $\pi_B^*$ without the cutoff.
For inexact solves and indicators, the analysis establishes qualitative convergence under accuracy conditions, leaving rates open.
The budget counts intervals on one grid and does not measure cumulative computational cost.

\Needspace{7\baselineskip}
\appendix
\setlength{\intextsep}{8pt plus 2pt minus 1pt}
\makeatletter
\renewcommand\section{\@startsection{section}{1}{\z@}%
  {-2.4ex \@plus -.4ex \@minus -.2ex}{1.2ex \@plus .2ex}%
  {\normalfont\Large\bfseries}}
\renewcommand\subsection{\@startsection{subsection}{2}{\z@}%
  {-2.2ex \@plus -.4ex \@minus -.2ex}{1ex \@plus .2ex}%
  {\normalfont\large\bfseries}}
\makeatother
\counterwithin{equation}{section}
\renewcommand{\theHequation}{\thesection.\arabic{equation}}

\section{Consistency of time sampling}\label{app:sampling-proof}

\begin{proof}[Proof of Proposition~\ref{prop:consistency}]
\emph{Step 1. Approximation of the continuous solution.}
Set $Z^*=P_\pi Z$, with value $Z_i^*$ on $I_i$, using the projection in~\eqref{eq:step-projection}.
We first show that $\Hn{Z-Z^*}\to0$ as $h_\pi\to0$.
For a simple predictable process $\psi$ on finitely many deterministic intervals, $P_\pi\psi=\psi$ on every grid interval containing no breakpoint in its interior.
The union of the remaining intervals has length at most the number of breakpoints times $h_\pi$.
By contractivity of the orthogonal residual projection on this union, $\Hn{\psi-P_\pi\psi}\to0$.
The conclusion for general $Z$ follows from
\[
 \Hn{Z-P_\pi Z}\le \Hn{Z-\psi}+\Hn{\psi-P_\pi\psi}
\]
and density of simple predictable processes in $\mathcal H$.
The grids need not be nested.

For $t\in I_i$ write $k_t=k(t,\Theta_t)$ and $k_t^*=k(t_i,X_{t_i},Y_{t_i},Z_i^*)$.
Decompose the difference through $k(t_i,\Theta_t)$ to separate the sampling and state approximation errors.
With $\omega_X(h)=\sup_{|s-t|\le h}\N{X_s-X_t}$ and $\omega_Y$ defined analogously, Assumption~\ref{ass:coefficients} gives
\[
 \Hn{k-k^*}\le \tau_\pi
 +\sqrt T\big(L_{kx}\omega_X(h_\pi)+L_{ky}\omega_Y(h_\pi)\big)
 +L_{kz}\Hn{Z-Z^*}.
\]
Uniform mean-square continuity of $X,Y$ on $[0,T]$, the projection limit above and $\tau_\pi\to0$ imply
\[
 d_\pi:=\Hn{Z-Z^*}+\sum_{k\in\{b,\sigma,f\}}\Hn{k-k^*}\longrightarrow0.
\]

\emph{Step 2. Comparison with the discrete fixed point.}
Let $V_\pi$ consist of the nodal states $(X_{t_j},Y_{t_j})$ and the controls $Z_i^*$.
Write $(X',Y',Z')=\mathcal T_\pi V_\pi$.
Subtracting the continuous equations at $t_j$ gives
\begin{align*}
 X'_j-X_{t_j}
 &=\int_0^{t_j}(b_s^*-b_s)\,ds+\int_0^{t_j}(\sigma_s^*-\sigma_s)\,dW_s,\\
 Y'_j-Y_{t_j}
 &=\E_j\int_{t_j}^T(f_s^*-f_s)\,ds .
\end{align*}
The terminal terms cancel because the input contains $X_T$.
Cauchy--Schwarz, It\^o isometry and contractivity of conditional expectation bound the two $L^2$ norms, uniformly in $j$, by $(\sqrt T+1)d_\pi$ and $\sqrt T d_\pi$, respectively.

For the control, define
\[
 \Gamma=g(X_T)+\int_0^T f_t\,dt,\qquad
 \Gamma^*=g(X_T)+\int_0^T f_t^*\,dt .
\]
In the representation $\Gamma=Y_{t_0}+\int_0^T Z_t\,dW_t$, only the stochastic integral on $I_i$ contributes to the conditional cross moment with $\Delta W_i$.
Conditional It\^o isometry on $I_i$ therefore gives
\[
 z_i(\Gamma)=h_i^{-1}\E_i[\Gamma\Delta W_i^\top]
            =h_i^{-1}\E_i\int_{I_i}Z_s\,ds=Z_i^*.
\]
The grid map gives $Z'_i=z_i(\Gamma^*)$.
By linearity, $Z'_i-Z_i^*=z_i(\Gamma^*-\Gamma)$, so~\eqref{eq:projection-bound} with $\Psi=\Gamma^*-\Gamma$ gives
\[
 \sum_i h_i\E|Z'_i-Z_i^*|^2
 \le\N{\Gamma^*-\Gamma}^2\le T d_\pi^2.
\]

Let $V_\pi^{\rm E}$ be the Euler fixed point.
Here and below, $C$ denotes a grid-independent constant that may change between estimates.
In the distance $D_\pi$ defined in the proof of Theorem~\ref{th:reliability}, the preceding bounds give $D_\pi(V_\pi,\mathcal T_\pi V_\pi)\le C d_\pi$.
The triangle inequality and the contraction with factor $q<1$ imply
\begin{align*}
 D_\pi(V_\pi,V_\pi^{\rm E})
 &\le D_\pi(V_\pi,\mathcal T_\pi V_\pi)
     +D_\pi(\mathcal T_\pi V_\pi,\mathcal T_\pi V_\pi^{\rm E})\\
 &\le C d_\pi+qD_\pi(V_\pi,V_\pi^{\rm E}).
\end{align*}
Dividing by $1-q$ bounds both nodal errors and $\Hn{Z^*-Z^\pi}$ by $C d_\pi$.
Adding $\Hn{Z-Z^*}$ gives $e_\pi\le C d_\pi$.

\emph{Step 3. Convergence of the global indicator.}
Write $k^\pi_t=k_i$ for $t\in I_i$.
The Lipschitz bound at $t_i$ gives $\Hn{k^\pi-k^*}\le C d_\pi$ by Step 2.
Adding $\Hn{k^*-k}$ gives $\Hn{k^\pi-k}\le C d_\pi$.
Comparing the frozen extensions with the continuous states over $[t_i,t]$, for $t\in I_i$, yields
\begin{align*}
 \N{\bar X_t-X_t}&\le \N{X_i-X_{t_i}}
       +\sqrt T\Hn{b^\pi-b}+\Hn{\sigma^\pi-\sigma},\\
 \N{\bar Y_t-Y_t}&\le \N{Y_i-Y_{t_i}}
       +\sqrt T\Hn{f^\pi-f}+\Hn{Z^\pi-Z}.
\end{align*}
Both right-hand sides are at most $C d_\pi$.
Decomposing $R_t^k$ through $k_t$ and using Assumption~\ref{ass:coefficients} gives $\Hn{R^k}\le C d_\pi$.
Summing~\eqref{eq:interval-bounds} and using $h_i\le h_\pi$ gives
\[
 \sum_i(B_i+V_i+G_i+D_i^\sigma)
 \le (T+2h_\pi)\Hn{R}^2+\Hn{R^\sigma}^2\le C d_\pi^2 .
\]
Finally, summing $Y_{i+1}-Y_i=-h_i f_i+Z_i\Delta W_i+\xi_i$ and subtracting the continuous equation gives
\[
 \sum_i\xi_i=g(X_N)-g(X_T)-(Y_0-Y_{t_0})
 +\int_0^T(f^\pi_t-f_t)\,dt-\int_0^T(Z^\pi_t-Z_t)\,dW_t .
\]
The right-hand side has norm at most $L_g\N{X_N-X_T}+\N{Y_0-Y_{t_0}}+\sqrt T\Hn{f^\pi-f}+\Hn{Z^\pi-Z}$.
Orthogonality yields $\sum_i Q_i=\N{\sum_i\xi_i}^2\le C d_\pi^2$.
This proves $\ind(\pi)\le C d_\pi^2$.

\emph{Step 4. Consistency under time continuity.}
For $t\in I_i$, $|t_i-t|\le h_\pi$.
Under Assumption~\ref{ass:time}, $k(t_i,\Theta_t)\to k(t,\Theta_t)$ almost everywhere as $h_\pi\to0$.
The common exceptional set in Assumption~\ref{ass:time} makes this pointwise convergence valid also at the random spatial argument $\Theta_t$.
By Assumption~\ref{ass:coefficients}, the squared differences defining $\tau_\pi^2$ are bounded by $C(1+|X_t|^2+|Y_t|^2+|Z_t|^2)$, which is integrable with respect to $dt\,d\mathbb P$.
Dominated convergence gives $\tau_\pi\to0$.
\end{proof}

\section{Limitations of local marking}
\label{app:marking-limits}
In both examples $T=1$, $x_0=0$ and $b=f=0$.
The diffusion is deterministic and $L_g=1$, so $\kappa_{21}=1$ is the only nonzero entry of $\mathsf K$ and Assumption~\ref{ass:stability} holds.

\paragraph{Failure of strict decrease at every round.}
Take $g(x)=x$ and $\sigma(t)=\sin(2^m\pi t)$ for any integer $m\ge1$.
Then $Y=X$, $Z_t=\sigma(t)$ and the Euler controls are the left samples of $\sigma$.
By It\^o isometry the two terminal state errors and the integrated control error each contribute $\sum_i D_i^\sigma$.
Start from the single interval $[0,1]$ (round zero) and bisect each marked interval once per round, with no additional splits.
On every grid obtained after at most $m$ rounds, all nodes are integer multiples of $2^{-m}$.
Hence all left-endpoint samples vanish and
\[
 e_\pi^2=3\ind(\pi)=3\int_0^1\sigma(t)^2\,dt=3/2.
\]
A stopping rule based solely on failure of strict decrease would therefore leave a positive strong error.
This does not contradict convergence under continued refinement satisfying Assumption~\ref{ass:mark}, as established in Theorem~\ref{th:adaptive}.

\paragraph{Failure when the marking fraction tends to zero.}
Now take $\sigma=1$ and $g(x)=\cos x$.
It\^o's formula gives
\[
 X_t=W_t,\qquad Y_t=e^{(t-1)/2}\cos W_t,\qquad
 Z_t=-e^{(t-1)/2}\sin W_t.
\]
Both states are exact at the nodes.
Since $Z$ is a martingale, its conditional average on $I=[a,c)$ is $Z_a$, the Euler control.
All coefficient residuals vanish.
Using $\E|Z_t|^2=e^{-1}\sinh t$ and It\^o isometry gives
\begin{equation}\label{eq:cosine-score}
 \begin{aligned}
 S(I)=Q(I)
 &=\int_a^c\E|Z_t-Z_a|^2\,dt\\
 &=e^{-1}\big(
 \cosh c-\cosh a-(c-a)\sinh a
 \big).
 \end{aligned}
\end{equation}
Summing~\eqref{eq:cosine-score} gives $e_\pi^2=\ind(\pi)$ on every grid.

Start with two equal intervals and bisect every interval on the right half at each round.
Taylor's formula gives $S(I)\le e^{-1}\cosh(1)|I|^2/2$.
If the largest right-hand step is $h$, the marked sum is at most $e^{-1}\cosh(1)h/4$ and tends to zero.
The left interval persists, so
\[
 \lim_{n\to\infty} e_{\pi_n}^2
 =\lim_{n\to\infty}\ind(\pi_n)=e^{-1}\big(\cosh(1/2)-1\big)>0.
\]
Both the ratio of the marked sum to the global indicator and the ratio of the marked maximum to the global maximum are positive but tend to zero.
Taking their minimum as $\theta_n$ satisfies both marking inequalities on round $n$.
However, neither inequality can hold on infinitely many rounds with a fixed $\theta>0$, as required by Assumption~\ref{ass:mark}.

\section{Weighted orthogonal increments}\label{app:weighted-jumps}

\begin{proof}[Proof of Lemma~\ref{lem:weighted-jumps}]
All constants below are independent of the grid.
We use $\kappa_{ij}$ and $\lambda$ from Assumption~\ref{ass:stability} and abbreviate $s=L_{\sigma z}$, $p=\kappa_{21}$ and $q=\kappa_{22}$ in this proof.
The forward state dimension is denoted by $n$.

\emph{Step 1. Uniform Lipschitz bounds for the discrete fields.}
Restart the Euler system at $t_i$ from a deterministic state $x$, using the augmented natural filtration of $(W_t-W_{t_i})_{t\ge t_i}$.
The initial sigma-field is trivial up to null sets.
Since the remaining horizon is at most $T$, the comparison matrix in~\eqref{eq:map-estimate} also applies to this system.
Denote the initial backward value and control by $u_i(x)$ and $v_i(x)$, respectively, and set $u_N=g$.
For two starts $x,x'$ driven by the same increments set
\[
 U=\max_{j\ge i}\N{\delta X_j},\qquad
 D^2=\sum_{j=i}^{N-1}h_j\N{\delta Z_j}^2,\qquad
 H=\max\{D,\max_{j\ge i}\N{\delta Y_j}\}.
\]
The two rows give $U\le|x-x'|+\kappa_{11}U+\kappa_{12}H$ and $H\le pU+qH$.
In particular $H\le L|x-x'|$ for $L=p/\lambda$, and $H\le pU/(1-q)$.
Apply~\eqref{eq:projection-bound} on this tail to $\delta\Gamma$ with $\Gamma=g(X_N)+\sum_{j=i}^{N-1}h_j f_j$.
The mean of $\delta\Gamma$ is $\delta Y_i$ and its control projections have total squared norm $D^2$.
Hence
\[
 |\delta Y_i|^2+D^2\le\N{\delta\Gamma}^2
 \le (pU+qH)^2\le \big(pU/(1-q)\big)^2.
\]
In each forward stochastic sum, separate the difference caused by changing $Z$ alone, with $X,Y$ fixed.
This stochastic sum has zero mean and $L^2$ norm at most $sD$.
By orthogonality, its sum with the deterministic initial difference has norm at most $(|x-x'|^2+s^2D^2)^{1/2}$.
Estimating the remaining terms as in the first row of~\eqref{eq:map-estimate} gives
\[
 [1-\kappa_{11}-(\kappa_{12}-s)p/(1-q)]U
 \le (|x-x'|^2+s^2D^2)^{1/2}.
\]
The bracket equals $(\lambda+sp)/(1-q)>0$.
Substitute the resulting bound for $U$ into the estimate of $|\delta Y_i|^2+D^2$ to obtain
\begin{equation}\label{eq:restart-lipschitz}
 |\delta Y_i|^2+(1-s^2 M^2)D^2\le M^2|x-x'|^2,\qquad
 M=\frac p{\lambda+sp},\qquad sM<1 .
\end{equation}
Hence $\operatorname{Lip}(u_i)\le M$, including $u_N=g$ since $\lambda+sp=(1-\kappa_{11})(1-q)-(\kappa_{12}-s)p\le1$ and $p\ge L_g$.
Also $\sqrt{h_i}\operatorname{Lip}(v_i)\le L$ for $i<N$.
For a simple $\F_{t_i}$-measurable initial state, construct the solution by pasting the deterministic-start solutions on the corresponding events.
Independence of future increments and the two-row comparison bound extend this construction to square-integrable initial states by density.
Uniqueness yields $Y_i=u_i(X_i)$ and $Z_i=v_i(X_i)$.
Applying the contraction to zero input gives $\sup_i|u_i(0)|\le C$ and bounds $\max_i(\N{X_i}+\N{Y_i})+\Hn{Z^\pi}$.
Linear growth, Cauchy--Schwarz and the martingale maximal inequality in the forward equation then give $\E\max_i|X_i|^2\le C$.

\emph{Step 2. Differentiability and one-step identities.}
First assume that the data are smooth in the spatial variables with bounded first derivatives.
We prove that the discrete fields are $C^1$ by backward induction.
Given a trial pair $(y,z)$ at $x$, take the corresponding forward step $x_+$ and solve the remaining system exactly.
With $h=h_i$ and $G=\Delta W_i/\sqrt h$ the two initial defects are
\[
 F_y=y-\E[u_{i+1}(x_+)]-hf(t_i,x,y,z),\qquad
 F_z=z-h^{-1/2}\E[u_{i+1}(x_+)G^\top].
\]
Apply the tail map of Theorem~\ref{th:reliability} to the trial values and their exact continuation.
It leaves the entire forward path and all later backward values and controls unchanged.
At the initial node its outputs are $y-F_y,z-F_z$.
Thus in the norms of Step 1, the differences from the fixed point satisfy
\[
 U\le\kappa_{11}U+\kappa_{12}H,\qquad
 H\le pU+qH+\max\{|F_y|,\sqrt h|F_z|\}.
\]
Inverting these inequalities gives
\[
 \max(|y-u_i(x)|,\sqrt h|z-v_i(x)|)
 \le (1-\kappa_{11})\lambda^{-1}\max(|F_y|,\sqrt h|F_z|).
\]
By induction from $u_N=g$, bounded first derivatives and Gaussian moments justify differentiation under the expectation.
At a zero of $(F_y,F_z)$, a displacement $t$ in a direction in the kernel of its Jacobian with respect to $(y,z)$ produces defects $o(|t|)$.
The preceding error bound forces that direction to be zero.
The Jacobian is square and hence invertible.
The implicit function theorem and uniqueness therefore give $C^1$ fields on the fixed grid.

Write $P_i=Du_i(X_i)$, $P=P_{i+1}$ and $J$ for the derivative of the next forward state with respect to the current one.
Write $B,D_\sigma,F$ for the total derivatives of $b,\sigma,f$ along $x\mapsto(x,u_i(x),v_i(x))$ at $X_i$.
For a bounded $\F_{t_i}$-measurable direction $w$ the differentiated equations are
\[
 \begin{aligned}
 Jw&=w+hBw+\sqrt h(D_\sigma w)G,\\
 \E_i[PJw]&=P_iw-hFw,\qquad
 \E_i[(PJw)G^\top]=\sqrt h\,Dv_i(X_i)w .
 \end{aligned}
\]
Here the spatial derivative holds $G$ fixed.
For an $n\times n$ matrix $A$ apply each derivative to its columns, for example $|D_\sigma A|^2=\sum_{j=1}^n|D_\sigma(A e_j)|^2$ for the standard basis $(e_j)$.
Step 1 gives $\|P_i\|_{\rm op}\le M$ and $\sqrt h\|Dv_i(X_i)\|_{\rm op}\le L$.

\emph{Step 3. Conditional gradient variances.}
Set $\ell=s+\lambda/[2(1+p)]$.
Then $\ell>s$ and $1-\ell M\ge\lambda/[2(\lambda+sp)]>0$.
Define
\[
 R_i=I_n-\ell^2P_i^\top P_i,\quad \mathsf H=R_i^{-1},\quad
 \Phi_i=\operatorname{tr}(R_i^{-1}),\quad
 \mathcal V_i=\E_i|PJ\mathsf H-\E_i[PJ\mathsf H]|^2 .
\]
By~\eqref{eq:restart-lipschitz}, $(1-\ell^2M^2)I_n\preceq R_i\preceq I_n$, so $|\mathsf H|,\Phi_i$ are uniformly bounded.
Put
\[
 \mathsf B=hB\mathsf H,\quad \mathsf D=\sqrt h\,D_\sigma \mathsf H,\quad
 \mathsf F=hF\mathsf H,\quad \mathsf U=\sqrt h\,Dv_i(X_i)\mathsf H .
\]
For each column $w=\mathsf H e_j$, the coordinates of $G$ are conditionally orthonormal.
The last identity of Step 2 and Bessel's inequality give
\[
 h|Dv_i(X_i)w|^2=|\E_i[(PJw-\E_i[PJw])G^\top]|^2
 \le \E_i|PJw-\E_i[PJw]|^2 .
\]
Summing over the columns gives $|\mathsf U|^2\le\mathcal V_i$, with constant one; this is needed to absorb the control-dependent diffusion term below.
Also $|\mathsf U|\le L|\mathsf H|$.
For $R=I_n-\ell^2 P^\top P>0$ and any $n\times n$ matrix $A$, completing the square gives
\[
 \operatorname{tr}R^{-1}=2\operatorname{tr}A-|A|^2+\ell^2|PA|^2+
 |R^{1/2}(R^{-1}-A)|^2 .
\]
Use $A=J\mathsf H$ at the next node and $A=\mathsf H$ at the current node.
The current square vanishes.
The column identities of Step 2 give
\[
 \E_i|J\mathsf H|^2=|\mathsf H+\mathsf B|^2+|\mathsf D|^2,\qquad
 \E_i|PJ\mathsf H|^2=|P_i\mathsf H-\mathsf F|^2+\mathcal V_i .
\]
Use $\E_i[J\mathsf H]=\mathsf H+\mathsf B$ and $I_n-\mathsf H=-\ell^2P_i^\top P_i\mathsf H$ for the linear terms.
Subtracting and dropping the next nonnegative square yields
\begin{align*}
 \E_i\Phi_{i+1}-\Phi_i
 &\ge \ell^2\mathcal V_i-|\mathsf D|^2-|\mathsf B|^2
      +\ell^2|\mathsf F|^2
      -2\ell^2\langle P_i\mathsf H,\mathsf F+P_i\mathsf B\rangle .
\end{align*}
The chain rule gives $|\mathsf D|\le\sqrt h(L_{\sigma x}+M L_{\sigma y})|\mathsf H|+s|\mathsf U|$ and $|\mathsf B|+|\mathsf F|\le C(h+\sqrt h|\mathsf U|)$.
Thus $|\mathsf B|^2\le Ch$ and $|\mathsf D|^2\le s^2\mathcal V_i+C(h+\sqrt{h\mathcal V_i})$.
Young's inequality gives
\[
 \E_i\Phi_{i+1}-\Phi_i\ge
 (\ell^2-s^2)\mathcal V_i-C(h+\sqrt{h\mathcal V_i})
 \ge \tfrac12(\ell^2-s^2)\mathcal V_i-C'h .
\]
For any starting index $i$, apply $\E_i$ to the corresponding inequalities at indices $j=i,\ldots,N-1$ and sum.
By the tower property the left side telescopes to $\E_i\Phi_N-\Phi_i$.
Uniform boundedness of $\Phi$ gives $\E_i\sum_{j=i}^{N-1}\mathcal V_j\le C$.
Now put $\omega_i=\E_i|P-\E_i P|^2$.
Since right multiplication by $\mathsf H\succeq I_n$ cannot decrease the Hilbert--Schmidt norm, use $P\mathsf H=PJ\mathsf H-P(J-I_n)\mathsf H$ and contractivity of centering to get
\[
 \omega_i\le 2\mathcal V_i+2M^2(|\mathsf B|^2+|\mathsf D|^2)
 \le C(\mathcal V_i+h),\qquad \E_i\sum_{j\ge i}\omega_j\le C .
\]

\emph{Step 4. Bound on the weighted orthogonal increments.}
Condition at $t_i$.
The derivative of $Y_{i+1}$ with respect to $G$ is $\sqrt h P\sigma_i$.
Gaussian integration by parts gives $Z_i=(\E_i P)\sigma_i$.
Hence $|Z_i|\le M|\sigma_i|$ and $(1-sM)|\sigma_i|\le C(1+|X_i|)$ by Step 1.
As a function of $G$, $Y_{i+1}-\sqrt h Z_iG$ has conditional mean $\E_iY_{i+1}$ and Gaussian derivative $\sqrt h(P-\E_iP)\sigma_i$.
Applying the Gaussian Poincar\'e inequality componentwise to this function gives
\[
 \E_i|\xi_i|^2\le h\E_i|(P-\E_i P)\sigma_i|^2
 \le Ch(1+|X_i|^2)\omega_i .
\]
With $A_j^*=1+\max_{l\le j}|X_l|^2$ and $A_{-1}^*=0$, write $A_j^*=\sum_{i\le j}(A_i^*-A_{i-1}^*)$.
Each difference is nonnegative and $\F_{t_i}$-measurable, so the conditional tail bound gives
\[
 \sum_j Q_j/h_j\le C\E\sum_j A_j^*\omega_j
 = C\sum_i\E\left[(A_i^*-A_{i-1}^*)\E_i\sum_{j\ge i}\omega_j\right]
 \le C'\E A_N^*\le C'' .
\]

To remove the smoothness assumption, convolve the coefficients and $g$ in the spatial variables with smooth probability kernels supported in balls of radius $\epsilon\le1$.
This preserves the separate Lipschitz bounds and changes the functions uniformly by $O(\epsilon)$.
The two-row stability estimate with this forcing gives $\max_i\N{Y_i^\epsilon-Y_i}\le C\epsilon$.
The orthogonal residual projection is a contraction, so $|\sqrt{Q_i^\epsilon}-\sqrt{Q_i}|\le C\epsilon$.
The weighted estimate for the smoothed data has a constant independent of both the grid and $\epsilon$.
On each fixed finite grid, let $\epsilon\to0$ in the sum of weighted squared residuals.
The same bound then holds on every deterministic grid for the original data.
\end{proof}

\section{The oscillatory family}\label{app:rotation}
\subsection{Control variation and local indicators}

\begin{proof}[Proof of Lemma~\ref{lem:rot-control}]
\emph{Step 1. The continuous solution.}
We seek a solution with deterministic amplitudes $v(t),w(t)\in\R^2$ of the form
\[
 Y_t=\RR(4X_t)v(t),\qquad Z_t=\RR(4X_t)w(t).
\]
Since $\RR'(\theta)=J\RR(\theta)$ and $\RR''(\theta)=-\RR(\theta)$, the martingale term in It\^o's formula requires $w=4sJv$, where $s$ is the diffusion along the solution.
Put $c=e_1\tr v$.
If the projections in the two feedback terms are inactive, then $P=c$ and $H=4sc$.
Substitution into the forward coefficients and matching the backward drift yield the following algebraic relations and terminal value problem for $v$, where $b_*$ and $s$ are the forward drift and diffusion along the solution:
\begin{equation}\label{eq:ode}
 \begin{aligned}
 s&=\frac{1+\eps\varphi+\beta c}{1-8\beta c},&
 b_*&=\beta(2+4s)c,\qquad w=4sJv,\\
 v'&=(8s^2-\gamma)v-4(b_*+\gamma s)Jv-\gamma e_1,
 &v(1)&=A e_1 .
 \end{aligned}
\end{equation}
Define $s_-=29/32$, $s_+=35/32$ and $\omega=4(1/16+\gamma s_+)=67/128<\pi/2$.
On $|v|\le A$, substitution in~\eqref{eq:ode} gives $s_-\le s\le s_+$, $|b_*|\le1/16$, $|w|\le s_+$.
The denominator is separated from zero.
At $|v|=A$ the vector field in reversed time points inward because $8s_-^2A>\gamma(A+1)$.
Local existence and continuation within the disk therefore give a solution on $[0,1]$, with $|v'|$ uniformly bounded.

To make the lower bound explicit, write the propagator along this solution, from $u$ back to $t\le u$, as
\[
 \mathsf U(t,u)=\exp\!\left(-\int_t^u(8s^2-\gamma)\dd r\right)
 \RR\!\left(4\int_t^u(b_*+\gamma s)\dd r\right).
\]
The two matrix generators $I_2,J$ commute.
Variation of constants gives $v(t)=\mathsf U(t,1)A e_1+\gamma\int_t^1\mathsf U(t,u)e_1\dd u$.
Every rotation angle has absolute value at most $\omega<\pi/2$, so the first coordinates of the propagated terminal vector and forcing vectors are positive.
The terminal term alone gives
\begin{equation}\label{eq:sector}
 e_1\tr v(t)\ge c_*:=A e^{-8s_+^2}\cos\omega>0 .
\end{equation}
Set $\ddt X_t=b_*(t)\dd t+s(t)\dd W_t$, $Y_t=\RR(4X_t)v(t)$ and $Z_t=\RR(4X_t)w(t)$.
The amplitude bounds ensure that both projections are inactive, so $P=c$ and $H=4sc$.
Substitution recovers the algebraic relations in~\eqref{eq:ode}.
It\^o's formula gives the control $w$ and the drift in the rotating frame as $v'+4b_*Jv-8s^2v=-\gamma(e_1+v+w)$.
This verifies the representation.
The orientation of $Z_t$ is random for $t>0$.

\emph{Step 2. A lower bound for any adapted constant.}
For an interval $I=[a,r)$ of length $h$ and any square-integrable $\F_a$-measurable constant $L$ put $H_I(L)=\int_I\E|Z_t-L|^2\dd t$.
Given $\F_a$, the phase increment is Gaussian with variance $16\int_a^t s^2$.
The conditional mean rotation is a deterministic rotation multiplied by $e^{-8\int_a^t s^2}$.
By conditional projection,
\[
 \E|Z_t-L|^2\ge\E|Z_t-\E[Z_t\mid\F_a]|^2
 =|w(t)|^2(1-e^{-16\int_a^t s^2})\gtrsim t-a .
\]
Here $|w|\ge4s_-c_*$ and $1-e^{-16s_-^2 u}\ge(1-e^{-16s_-^2})u$ for $0\le u\le1$.
Hence $H_I(L)\gtrsim h^2$.

Recall that $\Var_I(z)$ is the squared $L^2(I)$ distance of a real function $z$ to the constants.
The reverse triangle inequality $|Z_t-L|\ge\big||w(t)|-|L|\big|$ gives $H_I(L)\ge\Var_I(|w|)$.
Put $B=4|v|/(1-8\beta c)$ and $U=B(1+\beta c)$.
Both are uniformly Lipschitz and $\inf B>0$ by~\eqref{eq:sector}.
Since $|w|=U+\eps B\varphi$, replacing $U,B$ by their values at $a$ introduces an $L^2(I)$ error of at most $Ch^{3/2}$.
Taking distances to constants gives
\[
 \eps B(a)\sqrt{\Var_I(\varphi)}
 \le\sqrt{\Var_I(|w|)}+Ch^{3/2},\qquad
 H_I(L)\gtrsim h^2+\eps^2\Var_I(\varphi).
\]
Indeed, the first inequality gives $\eps^2\Var_I(\varphi)\lesssim H_I(L)+h^3$, and $h^3\le h^2\lesssim H_I(L)$.

\emph{Step 3. Representation of the discrete solution.}
Write $\varsigma_i=\sigma_i$ for the discrete diffusion on step $i$.
Seek $Y_i=\RR(4X_i)v_i$ and $Z_i=\RR(4X_i)w_i$ with deterministic amplitudes.
Start from $v_N=A e_1$.
Given $v_{i+1}$, abbreviate $h=h_i$ and take a trial pair $(b,s)$ in $\mathcal D=[-1/16,1/16]\times[s_-,s_+]$.
Form
\begin{equation}\label{eq:fixed}
 \begin{aligned}
 d&=e^{-8s^2 h}\RR(4bh)v_{i+1},\qquad w=4sJd,
 &v&=\frac{d+h\gamma(e_1+w)}{1-h\gamma},\\
 b^+&=\beta(2e_1\tr v+e_2\tr w),
 &s^+&=1+\eps\varphi(t_i)+\beta(e_1\tr v+2e_2\tr w).
 \end{aligned}
\end{equation}
For $G\sim\mathcal N(0,h)$, the characteristic function and its derivative give $\E\RR(4sG)=e^{-8s^2h}I_2$ and $\E[G\RR(4sG)]=4sh e^{-8s^2h}J$.
Thus, at a fixed point $(b_i,\varsigma_i)$, the first row gives the conditional mean $d_i=\RR(-4X_i)\E_iY_{i+1}$, the projected control amplitude $w_i$ and the backward state relation $v_i=d_i+h\gamma(e_1+v_i+w_i)$.
The second row evaluates the forward coefficients, provided the nodal projections are inactive.

Assume $|v_{i+1}|\le A$.
Then $|w|\le s_+$ and
\[
 e^{-8s^2h}\sqrt{1+(4\gamma s h)^2}
 \le e^{-(8-8\gamma^2)s_-^2h}\le e^{-6h},\qquad
 |v|\le\frac{A e^{-6h}+\gamma h}{1-\gamma h}\le A.
\]
The last inequality follows from $1-e^{-6h}\ge h(1-e^{-6})$ for $0\le h\le1$.
Thus the nodal projections are inactive.
Moreover, since $|P|,|H|\le2$ and $|\varphi|\le1$, the trial map sends $\mathcal D$ into itself.
Continuity and Brouwer's fixed-point theorem give a fixed point of~\eqref{eq:fixed}.
Induction backwards gives deterministic coefficients at every step.
Forward substitution constructs a solution of~\eqref{eq:scheme}, which is unique by Theorem~\ref{th:reliability}.

For the resulting coefficients, the recursion from $v_{i+1}$ to $v_i$ is a rotation by $4b_i h+\arctan(4\gamma \varsigma_i h)$ times a positive factor, plus $h\gamma e_1/(1-h\gamma)$.
Indeed
\[
 v_i=\frac{(I_2+4\varsigma_i\gamma hJ)e^{-8\varsigma_i^2h}\RR(4b_i h)v_{i+1}
                   +h\gamma e_1}{1-h\gamma}.
\]
The angle has magnitude at most $\omega h$ and the factor is at least $e^{-8s_+^2 h}$.
Expanding the recursion from the terminal node, every propagated forcing vector has positive first coordinate and the terminal factor is at least $e^{-8s_+^2}$.
For $d_i$, the same argument uses only the angle $4b_i h$ and the factor $e^{-8\varsigma_i^2h}$ on the current step.
Thus $e_1\tr v_i\ge c_*$ and $e_1\tr d_i\ge c_*$ with the constant in~\eqref{eq:sector}.
In particular $e_2\tr w_i=4\varsigma_i e_1\tr d_i>0$.
Both feedback coordinates enter the discrete dynamics.

\emph{Step 4. Bounds for the local indicator.}
In the frame of $X_i$, the conditional mean of $Y_{i+1}$ is $d_i$ and its linear projection on $\Delta W_i$ is $w_i\Delta W_i$.
These terms are orthogonal in conditional $L^2$, and the orthogonal remainder is orthogonal to both.
Since rotations preserve norms, with $\lambda_i=16\varsigma_i^2h_i$ we obtain
\begin{align}
 Q_i
 &=|v_{i+1}|^2-|d_i|^2-h_i|w_i|^2 \notag\\
 &=|v_{i+1}|^2\big[1-(1+\lambda_i)e^{-\lambda_i}\big]
 =|v_{i+1}|^2\int_0^{\lambda_i}x e^{-x}\dd x .\label{eq:Q}
\end{align}
Bounding $e^{-x}$ on $[0,\lambda_i]$ by its endpoint values gives
\[
 128\varsigma_i^4|d_i|^2h_i^2\le Q_i\le128\varsigma_i^4|v_{i+1}|^2h_i^2 .
\]
The lower bound on $e_1\tr d_i$ from Step 3 gives $Q_i\asymp h_i^2$ on every grid.

Write $I=I_i=[a,r)$ and $h=h_i$.
The nodal coefficients and controls are bounded.
For $0\le u<h$ the frozen increments satisfy
\[
 \E[|\bar X_{a+u}-X_i|^2+|\bar Y_{a+u}-Y_i|^2]\lesssim u .
\]
The global Lipschitz bounds remain valid for the frozen states even if the projected arguments leave the disk.
Since $b,f$ are independent of time, $\E|R_{a+u}|^2\lesssim u$.
Cauchy--Schwarz gives $B_i\le\int_I\E|R_t|^2\dd t\lesssim h^2$ and $V_i\le G_i\lesssim h^3$.

Separate the explicit time variation of the diffusion from its spatial variation:
\[
 R^\sigma_t=\eps[\varphi(t)-\varphi(a)]+\rho_t,\qquad
 \rho_t=\sigma(a,\bar X_t,\bar Y_t,Z_i)-\varsigma_i,\qquad
 \int_I\E|\rho_t|^2\dd t\lesssim h^2 .
\]
The reverse triangle inequality in $L^2(I\times\Omega)$ gives $|\sqrt{D_i^\sigma}-\eps\sqrt{D_\varphi(I)}|\le Ch$.
In particular $\eps^2 D_\varphi(I)\le2D_i^\sigma+2C^2h^2$.
Since $Q_i\asymp h^2$, this proves the lower indicator bound in \eqref{eq:rot-score}.
The upper bound follows from the same norm inequality and the bounds on the other four contributions.
\end{proof}

\subsection{Uniform comparison of profile approximation errors}\label{app:phase}

\begin{proof}[Proof of Lemma~\ref{lem:shape}]
Set $x=1/t-1/r$ and $\zeta=1/r\bmod 2\pi$.
Then $\varphi(t)=r^\alpha F_{r,\zeta}(x)$ with
\[
 F_{r,\zeta}(x)=(1+rx)^{-\alpha}\chi(\zeta+x),\qquad
 |\ddt t|=r^2(1+rx)^{-2}\dd x .
\]
The transformed phase interval is $[0,d/(1-rd)]$ up to endpoints if $a>0$, and unbounded if $a=0$.
In either case it contains $[0,d]$ up to endpoints, where $rx\le1$ since $rd=h/r\le1$.
Restricting the integral to this interval and then minimizing over constants gives
\begin{equation}\label{eq:change}
 \Var_I(\varphi)\ge\tfrac14 r^{2\alpha+2}\Var_{[0,d]}(F_{r,\zeta}).
\end{equation}

\emph{Short phase intervals.}
Consider the compact parameter set $0\le r\le1$, $\zeta\in\R/(2\pi\mathbb Z)$.
No member of the resulting family is constant on a nontrivial interval.
Otherwise analyticity would imply $\chi(\zeta+x)=c(1+rx)^\alpha$ for all $x\ge0$.
If $r>0$ and $c\ne0$, this contradicts boundedness of $\chi$; if $r=0$ or $c=0$, it contradicts nonconstancy.
For each parameter pair at least one derivative of positive order at zero is therefore nonzero.
By continuity and a finite subcover of the compact parameter set, there are an integer $M\ge1$ and $c_0>0$ such that $\max_{1\le j\le M}|F^{(j)}(0)/j!|\ge c_0$ uniformly.
All derivatives through order $M+1$ are bounded on $0\le x\le1$ uniformly over this compact parameter set.

For $d\le1/2$ the whole phase interval lies in $[0,2d]$.
Write $F(dy)=F(0)+\sum_{j=1}^M b_j y^j+O(d^{M+1})$ on $[0,2]$, with $b_j=d^j F^{(j)}(0)/j!$.
The remainder is uniform and $|b|\ge c_0d^M$.
On polynomials of degree at most $M$ with zero constant term, the $L^2(0,1)$ distance to constants defines a norm equivalent to the Euclidean norm of the coefficient vector $b$.
Thus for some fixed $d_*\le1/4$ and $0<d<d_*$,
\[
 d^{-1/2}\sqrt{\Var_{[0,d]}(F)}
 =\inf_{c\in\R}\|F(d\,\cdot)-c\|_{L^2(0,1)}
 \ge c_1|b|-C d^{M+1}\ge\tfrac12 c_1|b|.
\]
The same expansion on $[0,2]$, together with $|b|\ge c_0d^M$, bounds the full oscillation of $\varphi$ on $I$ by $Cr^\alpha|b|$.
Substitution in~\eqref{eq:change} gives $\Var_I(\varphi)\gtrsim r^{2\alpha+2}d|b|^2\gtrsim h(\osc_I\varphi)^2$, since $h=r^2d$.

\emph{Longer phase intervals.}
Fix $d_0>0$.
For $d\ge d_0$, partition a portion of $[0,d]$ into $\lfloor d/d_0\rfloor\ge d/(2d_0)$ disjoint blocks of length $d_0$.
On a block starting at $x_0$,
\[
 F_{r,\zeta}(x_0+y)=(1+rx_0)^{-\alpha}
 F_{r/(1+rx_0),\,\zeta+x_0}(y).
\]
Since $rx_0\le rd\le1$, the prefactor is at least $2^{-\alpha}$.
The squared distance to constants on $[0,d_0]$ is continuous in the parameters and strictly positive by nonconstancy.
Compactness gives a positive minimum.
Allowing a different minimizing constant on each block can only reduce the total error, so summing the blockwise lower bounds gives $\Var_{[0,d]}(F)\gtrsim d$.
Now~\eqref{eq:change} gives $\Var_I(\varphi)\gtrsim h r^{2\alpha}$, with a constant depending on $d_0$.
Taking $d_0=d_*$ and using $\osc_I\varphi\le2r^\alpha$ gives the remaining oscillation bound.
The first two inequalities in~\eqref{eq:shape} follow by definition.
\end{proof}

\section{Solver defects and indicator perturbations}\label{app:perturb-proof}

\begin{proof}[Proof of Lemma~\ref{lem:perturb}]
\emph{Step 1. Propagation of the discrete defects.}
Write $\delta X_j=\tilde X_j-X_j$, with the analogous difference notation for the backward state, the control and the sampled coefficients.
Use the discrete comparison norms
\[
 U=\max_j\N{\delta X_j},\qquad
 H=\max\{\max_j\N{\delta Y_j},\Hn{\tilde Z-Z^\pi}\}.
\]
Set $L_j=g(\tilde X_N)-g(X_N)+\sum_{i\ge j}h_i\delta f_i$.
The terminal difference is $\delta Y_N=L_N+d^g$, and subtraction of the two backward equations gives $\delta Y_i=\E_i[\delta Y_{i+1}]+h_i\delta f_i+d_i^y$.
Iterating conditional expectations gives $\delta Y_j=\E_j[L_j+D_j]$.
The martingale of the accumulated terminal and backward differences can therefore be written as
\[
 M_j:=\E_j[L_0+D_0]=\delta Y_j+\sum_{i<j}(h_i\delta f_i+d_i^y).
\]
Subtracting successive values and using the orthogonal increment decompositions gives
\[
 M_{i+1}-M_i=\delta Y_{i+1}-\E_i[\delta Y_{i+1}]
     =(\zeta_i-Z_i)\Delta W_i+\tilde\xi_i-\xi_i.
\]
The two terms are orthogonal in $L^2(\mathbb P)$ on each interval, and distinct martingale increments are orthogonal across intervals.
Consequently,
\begin{align*}
 \Hn{\zeta-Z^\pi}^2+\sum_i\N{\tilde\xi_i-\xi_i}^2
 &=\N{L_0+D_0-\E_0[L_0+D_0]}^2\\
 &\le(\kappa_{21}U+\kappa_{22}H+\delta_Y)^2 .
\end{align*}
Here we used $\N{L_j}\le L_g U+\sum_{i\ge j}h_i\N{\delta f_i}\le\kappa_{21}U+\kappa_{22}H$ and $\N{D_j}\le\delta_Y$, which also bound every $\N{\delta Y_j}$.
For the control, add $\Hn{\tilde Z-\zeta}\le\delta_Z$ to the bound for $\Hn{\zeta-Z^\pi}$.

The forward difference is $d_j^x+\sum_{i<j}(h_i\delta b_i+\delta\sigma_i\Delta W_i)$.
Using the first row of~\eqref{eq:map-estimate} for the two sums and combining both rows gives
\begin{equation}\label{eq:defect-propagation}
 (I-\mathsf K)\binom{U}{H}\le\binom{\delta_X}{\delta_Y+\delta_Z}.
\end{equation}
By Assumption~\ref{ass:stability}, $(I-\mathsf K)^{-1}$ is entrywise nonnegative.
Multiplication in~\eqref{eq:defect-propagation} therefore gives $U\le u$ and $H\le w$.
The discrete distance is at most $(U^2+2H^2)^{1/2}\le r$.
The second row defining $w$ also gives $\kappa_{21}u+\kappa_{22}w+\delta_Y=w-\delta_Z$, whence $\sum_i\N{\tilde\xi_i-\xi_i}^2\le(w-\delta_Z)^2$.

\emph{Step 2. Comparison of the frozen extensions.}
Write $\delta k_i=\tilde k_i-k_i$ and extend these differences as step processes.
Assumption~\ref{ass:coefficients} gives $\Hn{\delta k}\le\sqrt T(L_{kx}u+L_{ky}w)+L_{kz}w=D_k^*$.
For square-integrable $\F_{t_i}$-measurable coefficients $A,B$ of compatible dimensions,
\[
 \int_0^{h_i}\N{sA}^2\,ds=\tfrac{h_i^3}{3}\N{A}^2,\qquad
 \int_0^{h_i}\N{B(W_{t_i+s}-W_{t_i})}^2\,ds=\tfrac{h_i^2}{2}\N{B}^2.
\]
Relative to the squared step norms $h_i\N{A}^2$ and $h_i\N{B}^2$, these identities introduce factors at most $T^2/3$ and $T/2$, respectively.
Apply the triangle inequality to the nodal, drift and Brownian terms of each extension.
Taking $(A,B)=(\delta b_i,\delta\sigma_i)$ and $(-\delta f_i,\delta Z_i)$ gives the bounds $X_*$ and $Y_*$, respectively, for the $\mathcal H$ norms of $X^*-\bar X$ and $Y^*-\bar Y$.
For $\delta R^k=\tilde R^k-R^k$, subtracting the sampled coefficients as well gives
\[
 \Hn{\delta R^k}\le L_{kx}X_*+L_{ky}Y_*+L_{kz}w+D_k^*=R_k^* .
\]

\emph{Step 3. Perturbation of indicator square roots.}
By~\eqref{eq:budget}, $s_i$ is the product-space norm of
\[
 \big(\sqrt{T/h_i}\,\mu_i,\ A_i-\mu_i,
       \sqrt{h_i}\,\mathbf 1_{I_i}R,\ \mathbf 1_{I_i}R^\sigma,\ \xi_i\big).
\]
The first, second and fifth entries are measured in $L^2(\mathbb P)$, and the third and fourth in $\mathcal H$.
The reverse triangle inequality in this product space bounds $|\tilde s_i-s_i|$ by the norm of the difference of the two vectors.
Write $\delta R=(\delta R^b,\delta R^f)$ and $J_i=\int_{I_i}\delta R_t\,dt$.
Orthogonality of $\E_iJ_i$ and $J_i-\E_iJ_i$, followed by Cauchy--Schwarz and $T/h_i\ge1$, gives
\[
 (T/h_i)\N{\E_i J_i}^2+\N{J_i-\E_iJ_i}^2
 \le(T/h_i)\N{J_i}^2\le T\int_{I_i}\N{\delta R_t}^2\,dt .
\]
Adding the remaining three squared norms and summing yields
\[
 \|\tilde s-s\|_{\ell^2}^2
 \le(T+h_\pi)\Hn{\delta R}^2+\Hn{\delta R^\sigma}^2
      +\sum_i\N{\tilde\xi_i-\xi_i}^2.
\]
Substituting the bounds on the orthogonal increment differences from Step 1 and the residual differences from Step 2 gives $\|\tilde s-s\|_{\ell^2}\le\Lambda$ by~\eqref{eq:indicator-radius}.
Finally, $u,w\le r$, $0\le\delta_Z\le w$ and $h_\pi\le T$, so every term in~\eqref{eq:indicator-radius} is bounded by a grid-independent constant times $r^2$.
This proves $\Lambda\le Cr$.
\end{proof}

\bibliographystyle{fbsde-theory}
\bibliography{theory-references}
\end{document}